\documentclass[11pt]{amsart}
\usepackage[margin=1.0in]{geometry}
\usepackage{amsmath,amssymb,amsfonts,graphicx,color,fancyhdr,psfrag,comment,enumerate}
\usepackage[hyperpageref]{backref}
\usepackage[colorlinks=true, pdfstartview=FitV, linkcolor=blue, citecolor=blue, urlcolor=blue]{hyperref}

\usepackage[nodisplayskipstretch]{setspace}
\usepackage[utf8]{inputenc}

\usepackage{epstopdf}
\usepackage{mathrsfs}
\usepackage{epsfig}
\usepackage{hyperref}
\usepackage{ifthen}
\usepackage{float}
\usepackage{enumerate}
\usepackage{mathtools}
\usepackage[bottom]{footmisc}
\usepackage{tikz}
\usetikzlibrary{matrix,shapes,arrows,positioning,chains}
\usepackage{amssymb,amsmath,amsfonts}
\usepackage{bbm}
\usepackage[dvipsnames]{xcolor}
\usepackage[normalem]{ulem}

\numberwithin{equation}{section}

\DeclareMathOperator\supp{supp}
\newcommand{\R}{\mathbb R}

\newcommand{\C}{\mathbb C}

\newtheorem{theorem}{Theorem}[section]
\newtheorem{prop}[theorem]{Proposition}
\newtheorem{lemma}[theorem]{Lemma}

\newtheorem{corollary}[theorem]{Corollary}

\newcommand{\blue}[1]{\textcolor{blue}{#1}}

\newcommand{\Ha}{\mathbb{H}^n}

\usepackage{tikz}
\usepackage{pgfplots}
\pgfplotsset{compat=1.13,
	tick label style={color=white},
	label style={font=\small},
	legend style={font=\small}}

\usepackage{mathtools}

\allowdisplaybreaks

\newcommand{\He}{\mathbb{H}^n}

\newcommand {\Z}{\mathbb Z}

\newcommand {\vanish}[1]{\relax}

\numberwithin{equation}{section}
\protected\def\ignorethis#1\endignorethis{}
\let\endignorethis\relax

\title[Dimension free bounds]{Dimension free variational estimates for the Hardy--Littlewood averages on the Heisenberg group}

\author[Ganguly]{Pritam Ganguly}
\address[Pritam Ganguly]{ Stat-Math Unit,
Indian Statistical Institute, Kolkata, 203
BT Road, Baranagar, Kolkata 700108}\email{pritam1995.pg@gmail.com}

\author[Ghosh]{Abhishek Ghosh}
\address[Abhishek Ghosh]{Department of Mathematics, Indian Institute of Technology Madras, Chennai, 600036, India.}
\email{abhi@iitm.ac.in, abhi170791@gmail.com}

\author[Singh]{Rajesh K. Singh}
\address[Rajesh K. Singh]{Department of Mathematics \& Statistics, Gitam Institute of Science, GITAM University, Visakhapatnam- 530045, A.P., India}
\email{rsingh4@gitam.edu}


\begin{document}

	\begin{abstract}
In this article, we prove dimension-free variational inequalities for the Hardy--Littlewood averages over Kor\'anyi balls in the Heisenberg group $\mathbb H^{n}$. As key ingredients, we establish dimension-free Lipschitz estimates for the averaging operators and spectral estimates for	the Fourier transforms of the characteristic functions of Kor\'anyi-balls, with explicit control of the dependence on the dimension. Our approach combines Fourier integral operator techniques, based on the M\"uller--Seeger decomposition of Nevo--Thangavelu spherical means, with spectral methods involving a careful analysis of Laguerre functions of type $(n-1)$.
	\end{abstract}
	
	\maketitle	
	

\section{Introduction and main result}
The study of dimension-free estimates, now a vibrant theme in modern harmonic analysis, was initiated by Stein \cite{S}, who proved that the $L^p$ bounds, $1<p\leq\infty$, for the classical Hardy--Littlewood maximal operator on  $\mathbb R^n$ can be chosen independently of the dimension $n$. The key ingredient in his approach was the boundedness of the spherical maximal operator \cite{SteinSph}; see \cite{SS} for a detailed treatment of Stein's argument. This breakthrough inspired a systematic study of dimension-free inequalities for estimates for maximal operators associated with more general convex bodies. Most notable contributions in this direction come from  Bourgain \cite{Bour86a,Bour86b,Bour87,Bour14}, Carbery\cite{Carbery86}, M\"uller\cite{Muller}, which have played an extensive role in extending the theory to averages over various classes of symmetric convex bodies, including $\ell^q$ balls and cubes. See also Deleaval et al. \cite{DGM} for a comprehensive account of development in this direction.

As is clear from the description itself, the maximal estimates which control the largest value attained by a family of averages fail to provide information about how these averages fluctuate as the scale varies. This naturally leads to the study of variational inequalities. 

To be precise, for \(q\in[1,\infty)\), the \(q\)-variation seminorm of a
complex-valued function \(t\mapsto \mathfrak a_t(x)\) is defined by
\[
V_q(\mathfrak a_t(x):t\in I)=
\sup_{\substack{0<t_0<t_1<\cdots<t_J\\ t_j\in I}}
\left(\sum_{j=0}^{J-1}|\mathfrak a_{t_{j+1}}(x)-\mathfrak a_{t_j}(x)|^q\right)^{1/q},
\]
where $I$ is a subset of $(0, \infty)$ and the supremum is taken over all finite increasing sequences in $I.$  

Thus, rather than merely controlling the magnitude of the family, the variation seminorm measures its accumulated oscillations across different scales. As a matter of fact, they provide a finer form of control and, in particular, can yield pointwise convergence almost everywhere without requiring a separate convergence argument on a dense subclass. The origins of variational inequalities can be traced back to the pioneering work of L\'epingle \cite{Lepingle76} on martingale variations, later revisited and extended by Pisier--Xu \cite{PX}. Subsequently, through the influential contributions of Bourgain \cite{Bour89} and of Jones et al. \cite{JR,JSW},
variational inequalities have emerged as an important tool in ergodic theory and harmonic analysis. It is worth emphasising that establishing
variational inequalities is generally more challenging than proving the corresponding maximal estimates, as they require control not only over
the size of a family of operators but also over its oscillations across different scales. 

The question of whether this stronger control can also be made independent of the dimension was taken up by Bourgain, Mirek, Stein, and Wr\'obel in \cite{Bourgain-GAFA}.
They established dimension-free variational inequalities for Hardy--Littlewood averages over symmetric convex bodies in $\mathbb R^n$. In particular, if
\[
\mathbb M_rf(x)=\frac{1}{|B_r|}\int_{B_r}f(x-y)\,dy,\qquad r>0,
\]
denotes the Hardy--Littlewood averaging operator associated with the Euclidean ball $B_r$ of radius $r$ in $\mathbb R^n$, they proved that, for every $1<p<\infty$ and $q>2,$
\begin{equation}\label{eq:euclidean-variational}
	\left\|V_q\big(\mathbb M_rf:r>0\big)\right\|_{L^p(\mathbb R^n)}
	\leq C_{p,q}\|f\|_{L^p(\mathbb R^n)},
\end{equation}
where $C_{p,q}$ is independent of the dimension $n$. More generally, their results \cite[Theorems~1.3,~1.1]{Bourgain-GAFA} cover averages over $\ell^q$ balls for the full range $1<p<\infty$, and over arbitrary symmetric convex bodies when $3/2<p<4$, always with $q>2$. In a subsequent work \cite{Bourgain-AJM}, the same authors obtained dimension-free maximal and variational estimates for discrete Hardy--Littlewood averages over cubes in $\mathbb Z^n$. Further developments concerning dimension-free maximal estimates for discrete averages over balls and spheres can be found in \cite{Bourgain-survey, NW}. The variational estimates in \cite{Bourgain-GAFA, Bourgain-AJM} thus provide a variational counterpart to the classical dimension-free maximal theory, showing that uniform control extends beyond the size of averages to their oscillations across different scales.

The purpose of the present article is to investigate this phenomenon in the setting of the Heisenberg group. To make matters precise, we briefly introduce the necessary notation, referring the reader to Section~\ref{prelim} for further background and details. 

Let $\He=\C^n\times\R$ denote the $(2n+1)$-dimensional Heisenberg group, equipped
with its usual group law. We consider the Kor\'anyi norm
\[
|(z,t)| =\bigl(|z|^4+16t^2\bigr)^{1/4},\qquad (z,t)\in \C^n\times \R,
\]
and denote by $B_r$ the corresponding ball of radius $r>0$ centered at the identity. Setting $b_r=|B_r|^{-1}\mathbf 1_{B_r}$, for $f\in L^1_{\text{loc}}(\He)$, we define the Hardy--Littlewood averaging operators by
\[
M_rf=f*b_r,\qquad r>0.
\]
The associated maximal operator is given by
\[
\mathcal Mf(z,t)=\sup_{r>0}M_r|f|(z,t),\qquad (z,t)\in \He.
\]
Dimension-free $L^p$ estimates for $\mathcal M$ were established by Zienkiewicz \cite{Z}, while Li \cite{HQLi-Heisenberg} obtained related weak-type estimates. More recently, dimension-free vector-valued inequalities for the maximal operator $\mathcal{M}$, including extensions to UMD lattices were established by the first and the second authors in \cite{GG}. Despite these developments, the corresponding variational inequalities have not been investigated. To the best of our knowledge, even dimension-dependent variational estimates for these averaging operators were previously
unknown.  Our aim is to initiate their study and establish bounds that are uniform in the dimension.  Our main result is the following.
\begin{theorem}
\label{Main-thm-dimfree}
Let $1<p<\infty$ and $2<q<\infty.$ Then there exists a constant $C_{p, q}>0,$ such that
for every $n\geq 1$ and $f\in L^p(\He)$
\begin{align}
\label{main:result}
\|V_{q}(M_r f: r>0 )\|_{L^p(\Ha)}\leq C_{p, q}\|f\|_{L^p(\Ha)}.  
\end{align}
The constant $C_{p,q}$ is independent of the dimension.
\end{theorem}
An important consequence of our main theorem concerns the quantitative behaviour of the family of Hardy-Littlewood averages $(M_rf)_{r>0}$. In this connection, jump inequalities have proved particularly useful in the study of pointwise convergence in ergodic theory and harmonic analysis; see, for instance, \cite{JSW} and the references therein.   

For $\lambda>0$, let $N_\lambda(M_rf:r>0)(x)$ denote the supremum of all integers $N\geq1$ for which there exist
\[
0<s_1<t_1\leq s_2<t_2\leq\cdots\leq s_N<t_N
\]
such that
\[
|M_{t_j}f(x)-M_{s_j}f(x)|>\lambda,\qquad 1\leq j\leq N.
\]
In view of the pointwise inequality (see \cite[Section~1]{JSW})
	\[
	\lambda N_\lambda(M_rf:r>0)^{1/q}\leq V_q(M_rf:r>0).
	\]
	the following dimension-free jump inequality follows as an immediate consequence of our main theorem.
\begin{corollary}
  	Let $1<p<\infty$ and $q>2$. Then there exists a constant $C_{p,q}>0$, independent of  $n$, such that for every $n\geq1$ and $f\in L^p(\He)$,
		\begin{equation}\label{eq:jump-inequality}
			\left\|\sup_{\lambda>0}\lambda N_\lambda(M_rf:r>0)^{1/q}\right\|_{L^p(\He)}
			\leq C_{p,q}\|f\|_{L^p(\mathbb H^n)}.
		\end{equation}  
\end{corollary}
These estimates give us information about the rate of convergence of $M_rf$ as $r$ tends to zero, which is not captured by the corresponding maximal inequality.

We next outline the main ideas underlying the proof, placing our approach appropriately in the context of the existing variational theory and highlighting the additional difficulties arising in the setting of the  Heisenberg group. Following the standard approach to variational inequalities, we begin by decomposing the $q$-variation into its long and short components.  More precisely, for $q>2$,
	\[
		V_q(M_rf:r>0)	\leq C_q\Bigg(\mathcal V^{\mathrm{long}}_q(Mf)+
		\mathcal V^{\mathrm{short}}_2(Mf)
		\Bigg).
	\]
Here the long variation defined by  
\begin{align*}
   \mathcal V^{\mathrm{long}}_q(Mf):= V_q(M_{2^m}f:m\in\mathbb Z)
\end{align*}
measures the fluctuations of the averaging family along dyadic scales. On the other hand, the short variation, which captures the oscillations within individual dyadic intervals, is defined by
\begin{align*}
    \mathcal V^{\mathrm{short}}_2(Mf):=\left(\sum_{m\in\mathbb Z}V_2(M_rf:2^m\leq r\leq2^{m+1})^2\right)^{1/2}.
\end{align*}
As a matter of fact, the proof of Theorem~\ref{Main-thm-dimfree} reduces to establishing dimension-free $L^p$ bounds for these two components. 

This decomposition into long and short variations and estimating these components separately are standard in the literature; see, for instance, \cite{MST,Bourgain-GAFA}. Our approach is particularly close in spirit to the dimension-free variational estimates developed in \cite{Bourgain-GAFA}, where Littlewood--Paley decompositions, Fourier multiplier estimates, and interpolation play central roles. However, extending these ideas to the Heisenberg group introduces fresh difficulties. In fact, the underlying noncommutative structure and the geometry of Kor\'anyi balls complicate the Fourier-analytic treatment of the averaging operators, particularly when the estimates are required to hold uniformly in the dimension. 

The proof of our main result relies crucially on two principal ingredients. The first is a dimension-free Lipschitz estimate for the Hardy--Littlewood averaging operators. To establish this, we exploit the  M\"uller--Seeger decomposition of Nevo--Thangavelu spherical means, which allows us to obtain $L^p$ estimates for their logarithmic radial derivatives in a suitable fixed dimension.	We then use the rotational symmetry in $\He$  via the action of $U(n)$ to transfer these estimates to higher dimensions with constants independent of $n.$ Finally, representing the Kor\'anyi ball averages in terms of Nevo-Thangavelu spherical means and one-dimensional central averages, we obtain the desired dimension-free Lipschitz estimate.

The second, particularly important ingredient is the spectral analysis of the averaging operators with explicit dependence on the dimension. In contrast to the Euclidean setting, the group Fourier transform on $\He$ is operator-valued, which substantially complicates the picture. In fact,  the spectral coefficients (or the eigenvalues, to be exact)  $R_k(\lambda, b_r)$ of the Fourier transform $\widehat{b_r}(\lambda)$ of the characteristic function $b_r$ of the Kor\'anyi ball of radius $r$  involve Laguerre functions of type $(n-1)$. The main difficulty is that existing Laguerre function estimates do not explicitly track the dependence on the type, which in our setting is $(n-1)$. To overcome this difficulty, we exploit connection formulas for Laguerre polynomials, reducing the problem to estimates for Laguerre functions of a fixed type. A careful analysis of the resulting coefficients yields uniform spectral multiplier estimates at both low and high frequencies, together with suitable radial-derivative bounds. In particular, the high-frequency decay is stronger for $n\geq3$, while weaker estimates suffice for $n=1,2$, allowing us to establish the variational inequalities in all dimensions.

Finally, to estimate short variations $\mathcal V_2^{\mathrm{short}}$, our approach combines dimension-free Lipschitz estimates, obtained using the M\"uller--Seeger method, with $L^2$ estimates based on spectral analysis of the operators $\widehat{b_r}(\lambda)$. Together with dimension-free vector-valued maximal inequalities of the first two authors \cite{GG}, Littlewood--Paley theory, and interpolation, these yield the required bounds for the full range $1<p<\infty$. For long variations, we instead compare the Hardy--Littlewood averages with a suitably normalised Poisson semigroup associated with the sublaplacian. The known variational inequalities for this semigroup, combined with uniform spectral estimates, Littlewood--Paley theory, and interpolation, yield the desired dimension-free bounds. Altogether, though our approach follows the general framework of Bourgain et al. \cite{Bourgain-GAFA}, extending it to the Heisenberg group setting requires new analytic ingredients.

The paper is organised as follows. In the next section, we collect the necessary facts about harmonic analysis on the Heisenberg group, estimates of Laguerre functions, and the Littlewood-Paley decomposition. In Section~\ref{dim-free-lip-est-sec}, we prove the dimension-free Lipschitz estimate for the Hardy-Littlewood averages. Then, in Section~\ref{spectral-est-sec}, we first establish suitable estimates of the Laguerre functions associated with the Heisenberg group and use them to prove the spectral estimates for Kor\'anyi-ball averages. Finally, Section~\ref{Proof-of-the-main-result} is devoted to the dimension-free short- and long-variation inequalities, which together yield the main theorem. 

	\section{Preliminaries on the Heisenberg group}\label{prelim}
	We recall some basic facts concerning harmonic analysis on the
	Heisenberg group. Our notation and normalisations largely follow the monographs
	of Thangavelu \cite{TH1,TH2}; see also Folland \cite{Folland} and Folland--Stein \cite{FolS} for the
	representation-theoretic background.
	
	Let $\He=\mathbb C^n\times\mathbb R$ denote the $(2n+1)$-dimensional
	Heisenberg group equipped with the group law
	\begin{equation}\label{eq:heisenberg-group-law}
		(z,t)\cdot(w,s)
		=\left(z+w,\,t+s+\frac12\operatorname{Im}(z\cdot\overline w)\right),\quad (z,t),(w,s)\in \He,
	\end{equation}
	where $z\cdot\overline w=\sum_{j=1}^n z_j\overline{w_j}$. This is a
	step-two nilpotent Lie group whose center is $\{(0,t):t\in\mathbb R\}$.
	The Lebesgue measure $dz\,dt$ on $\mathbb C^n\times \mathbb R$ is both left- and right-invariant, and hence plays the role of the Haar measure on $\He.$ The convolution of two functions $f$ and $g$ on $\He$ is defined by 
		$$f\ast g(x)=\int_{\mathbb H^n}f(xy^{-1})g(y)\,dy.$$
	The Heisenberg group admits non-isotropic  dilations
	$$\delta_r(z,t)=(rz,r^2t),\qquad r>0,$$ and its homogeneous dimension is $Q=2n+2$.
	\subsection{Fourier transform on the Heisenberg group}	 The representation theory of $\He$ is well-understood.  In order to define the group Fourier transform, we use the Schr\"odinger representations as described below.  
		For every $\lambda\in\mathbb R^*:=\mathbb R\setminus\{0\}$, the Schr\"odinger representation $\pi_\lambda$ is realized on $L^2(\mathbb R^n)$ and is explicitly given by
	\begin{equation*}
		\begin{aligned}
			\pi_\lambda(x+iy,t)\varphi(\xi)
			&=
			e^{i\lambda t}
			e^{i\lambda(x\cdot\xi+\frac12x\cdot y)}
			\varphi(\xi+y),
		\end{aligned}
	\end{equation*}
	where $x,y,\xi\in\mathbb R^n$ and	$\varphi\in L^2(\mathbb R^n)$.
	These representations are known to be unitary and irreducible.
	By the Stone--von Neumann theorem (See \cite{Folland}), they account, up to
	unitary equivalence, for all irreducible unitary
	representations on which the centre acts by a nontrivial
	character.  Also, there is another class of finite-dimensional irreducible representations. As they do not contribute to the Plancherel measure, we will not describe them here.
	
	For $f\in L^1(\mathbb H^n)$, its group Fourier transform
	is the operator-valued function defined by
	\begin{equation*}
		\widehat f(\lambda)=	\int_{\mathbb H^n}f(z,t)\pi_\lambda(z,t)\,dz\,dt,
		\qquad \lambda\in\mathbb R^*.
	\end{equation*}
	The operator $\widehat f(\lambda)$ is bounded on $L^2(\mathbb R^n)$. For $f\in L^1\cap L^2(\mathbb H^n)$,
	$\widehat f(\lambda)$ is Hilbert--Schmidt for almost
	every $\lambda$, and the Plancherel formula reads
	\begin{equation}\label{plancherel}
 \int_{\mathbb{H}^n} |f(z,t)|^2 dz dt = (2\pi)^{-(n+1)}\int_{-\infty}^\infty \|\widehat{f}(\lambda)\|_{HS}^2 |\lambda|^n d\lambda,
	\end{equation}
	where $\|.\|_{HS}$ denotes the Hilbert-Schmidt norm.  This allows us to extend the Fourier transform as a unitary operator between $ L^2(\mathbb{H}^n) $ and the Hilbert space of Hilbert-Schmidt operator-valued functions on $ \mathbb R $ which are square integrable with respect to the Plancherel measure  $  (2\pi)^{-n-1} |\lambda|^n d\lambda.$
	
	Moreover, for suitable functions, the Fourier inversion formula is
	\begin{equation}\label{eq:group-inversion}
		f(z,t)
		=(2\pi)^{-n-1} 	\int_{\mathbb R}	\operatorname{tr}
		\left(
		\pi_\lambda(z,t)^*\widehat f(\lambda)
		\right)|\lambda|^n d\lambda.
	\end{equation}
	Now by definition of $\pi_{\lambda}$ and $\hat{f}(\lambda)$ it is easy to see that 
	$$\widehat{f}(\lambda)=\int_{\C^n}f^{\lambda}(z)\pi_{\lambda}(z,0)dz $$ where 
	$f^{\lambda}$ stands for the inverse Fourier transform of $f$ in the central variable:
	$$f^{\lambda}(z):=\int_{-\infty}^{\infty}e^{i\lambda.t}f(z,t)dt.$$

		\subsection{Fourier transform of radial functions and Laguerre functions}
	\label{subsec:radial-fourier}
	The group $U(n)$ acts on $\He$ via its standard action on the non-central variable. Given $\sigma\in U(n)$, we define $R_{\sigma}f(z,t)=f(\sigma.z,t)$. We say that a function $f$ on $\He$ is radial if it  is invariant under the action of $U(n)$ i.e., $R_{\sigma}f=f$ for all $\sigma\in U(n).$ The Fourier transforms of such radial integrable functions are  functions of the scaled Hermite operator $ H(\lambda):=-\Delta_{\mathbb R^n}+\lambda^2|x|^2.$ 
In fact, if  $$ H(\lambda) = \sum_{k=0}^\infty (2k+n)|\lambda| P_k(\lambda)$$ 
demonstrates the spectral decomposition of this operator, then for a radial integrable function $f$  on $\He$ we have
\begin{equation}
	\label{eq:radial-fourier-decomp}
	 \widehat{f}(\lambda)  = \sum_{k=0}^\infty  R_k(\lambda, f) P_k(\lambda).
\end{equation}
 Here, $P_k(\lambda)$ stands for the orthogonal projection of $L^2(\mathbb{R}^n)$ onto the $k^{th}$ eigenspace spanned by scaled Hermite functions $\Phi^{\lambda}_{\alpha}$ with $|\alpha|=k$. The coefficients $ R_k(\lambda,f) $ are given by
\begin{equation}\label{eq:radial-fourier-coeff}
	R_k(\lambda,f)  =  \frac{k!(n-1)!}{(k+n-1)!} \int_{\C^n}  f^{\lambda }(z) \varphi^{n-1}_{k,\lambda}(z)~dz.
\end{equation}	
In the above expression, $\varphi_{k,\lambda}^{n-1}$ stands for the (scaled) Laguerre function of type $(n-1)$ defined by  
	\begin{equation}\label{eq:laguerre-function-FT}
	\varphi_{k}^{n-1}(z)	=L_k^{n-1}\left(\frac{|z|^2}{2}\right)e^{-|z|^2/4}, \qquad \varphi_{k,\lambda}^{n-1}(z)=
	\varphi_k^{n-1}
	\left(\sqrt{|\lambda|}\,z\right),
\end{equation}
where $L_k^{n-1}$ denotes the Laguerre polynomial of type
$(n-1).$ 

We further note that the formula \eqref{eq:radial-fourier-decomp} is understood in the Hilbert--Schmidt-$L^2$ sense for radial functions in $L^1\cap L^2$, and extends appropriately to finite radial measures.

We also use this occasion to recall a few facts regarding Laguerre functions which will play a significant role in our analysis. To this end, we closely follow the notations of \cite[Chapter 1]{TH1}.
  For any $\alpha\geq -\frac{1}{2},$ the Laguerre polynomials of type $\alpha$ are defined by 
 $$e^{-t}t^{\alpha}L_k^{\alpha}(t)=\frac{1}{k!}\frac{d^k}{dt^k}(e^{-t}t^{k+\alpha}),\quad t>0,\ ~k\geq 0.$$ 
 The normalised Laguerre function of type $\alpha$ is defined by
\[
\mathcal{L}_k^\alpha(x)=
\left(
\frac{\Gamma(k+1)}{\Gamma(k+\alpha+1)}
\right)^{1/2}
e^{-x/2}x^{\alpha/2}L_k^\alpha(x).
\]
However, for our purposes, the following normalised Laguerre function of type $\alpha$ will be particularly useful:
\begin{equation}
    \label{def:lag-psi}
    \psi_k^\alpha(s)
=\frac{\Gamma(k+1)\Gamma(\alpha+1)}  {\Gamma(k+\alpha+1)}
L_k^\alpha\!\left(\frac{s^2}{2}\right)e^{-s^2/4},\quad s>0.
\end{equation}
Note that \[
\psi_k^\alpha(0)=1,\qquad
L_k^\alpha(0)=\frac{\Gamma(k+\alpha+1)}
     {\Gamma(k+1)\Gamma(\alpha+1)}.\]
Now using the definition of $\mathcal{L}_k^\alpha$, we can write
\begin{align*}
\psi_k^\alpha(s)
=\frac{\Gamma(k+1)\Gamma(\alpha+1)}
     {\Gamma(k+\alpha+1)}
\left(
\frac{\Gamma(k+\alpha+1)}{\Gamma(k+1)}
\right)^{1/2}
\mathcal{L}_k^\alpha\!\left(\frac{s^2}{2}\right)
\left(\frac{s^2}{2}\right)^{-\alpha/2}.
\end{align*}
Hence
\[
\left|\psi_k^\alpha(s)\right|
\le\left(\frac{\Gamma(k+1)}{\Gamma(k+\alpha+1)}\right)^{1/2}
\Gamma(\alpha+1)\left|\mathcal{L}_k^\alpha\!\left(\frac{s^2}{2}\right)\right|\left(\frac{s^2}{2}\right)^{-\alpha/2}.
\]
 Consequently, from the well-known estimate \cite[Lemma~1.5.3]{TH1} of $\mathcal L^\alpha_k$, the following estimate follows immediately.
 \begin{lemma}
 \label{lemma:est-psi-usual}
 	Let $\alpha\geq 0$ be fixed, and set $\nu=4k+2\alpha+2$ and $x=s^2/2.$
		Then there exist constants $C_\alpha>0$ and $\gamma>0$, independent of $k$ and $s$, such that
		\begin{equation}
			\label{est-psi-usual}
			|\psi_k^\alpha(s)|	\leq C_\alpha\left(\frac{\Gamma(k+1)}{\Gamma(k+\alpha+1)}\right)^{1/2}
			x^{-\alpha/2}
			\begin{cases}
				(\nu x)^{\alpha/2},	& 0<x\leq \nu^{-1},\\[4pt]
				(\nu x)^{-1/4},& \nu^{-1}\leq x\leq \nu/2,\\[4pt]
				\nu^{-1/4}\bigl(\nu^{1/3}+|\nu-x|\bigr)^{-1/4},& \nu/2\leq x\leq 3\nu/2,\\[4pt]
				e^{-\gamma x},	& x\geq 3\nu/2.
			\end{cases}
		\end{equation}    
 \end{lemma}

	\subsection{Littlewood--Paley decomposition}
	\label{subsec:littlewood-paley}
	We next recall a dimension-free Littlewood--Paley
	inequality which will be used in the analysis of short
	variations. Our approach is based on Stein's theory of
	symmetric diffusion semigroups
	\cite[Chapters III--IV]{SteinLP}.
	
	Let $ \mathfrak{h}_n $ stand for the Heisenberg Lie algebra consisting of left-invariant vector fields on $ \mathbb{H}^n.$  A  basis for $ \mathfrak{h}_n $ is provided by the $ 2n+1 $ vector fields
	$$ X_j = \frac{\partial}{\partial{x_j}}+\frac{1}{2} y_j \frac{\partial}{\partial t}, \,\,Y_j = \frac{\partial}{\partial{y_j}}-\frac{1}{2} x_j \frac{\partial}{\partial t}, \,\, j = 1,2,..., n ,~\text{and}~  T = \frac{\partial}{\partial t}.$$ The sublaplacian on $\He$ is defined by $$\mathcal{L}:=-\sum_{j=1}^{n}(X_j^2+Y_j^2) .$$ This is a sub-elliptic operator and homogeneous of degree $2$ with respect to the non-isotropic dilation. The sublaplacian is also invariant under  rotation i.e., $R_{\sigma}\circ \mathcal{L}=\mathcal{L}\circ R_{\sigma},~\sigma\in U(n).$ 	Under the Schr\"odinger representation, the sub-Laplacian
	corresponds to the scaled Hermite operator:
	\[
	d\pi_\lambda(\mathcal L)=H(\lambda),
	\]
	where $d\pi_{\lambda}$ is the corresponding derived representation of $\mathfrak{h}_n.$
	Consequently,
	\begin{equation}\label{eq:L-spectrum}
		d\pi_\lambda(\mathcal L)=\sum_{k=0}^{\infty}(2k+n)|\lambda|P_k(\lambda).
	\end{equation}
	We consider the dimension-normalized Poisson semigroup
	\begin{equation}\label{eq:Poisson}
		\mathbb P_t	=\exp\left(-t\sqrt{\mathcal L/n}\right),\qquad t>0,
	\end{equation}
	and define the dyadic operators
	\begin{equation}\label{eq:LP-differences}
		S_j=\mathbb P_{2^j}-\mathbb P_{2^{j+1}},
		\qquad j\in\mathbb Z.
	\end{equation}
	By the spectral theorem,
	\begin{equation}\label{eq:Poisson-multiplier}
		\widehat{\mathbb P_tf}(\lambda)
		=	\widehat f(\lambda)\sum_{k=0}^{\infty}e^{-t\sqrt{(2k+n)|\lambda|/n}}P_k(\lambda).
	\end{equation}
	Since $\mathcal L$ is a nonnegative self-adjoint operator
	and the heat semigroup generated by $\mathcal L/n$ is a
	symmetric diffusion semigroup, its Poisson subordinate
	semigroup $(\mathbb P_t)_{t>0}$ also belongs to this class.
	We shall use the following dimension-free form of the
	Littlewood--Paley inequality.
		\begin{lemma}[\cite{SteinLP}]
		\label{lem:LP}
		Let $1<p<\infty$. Then every $f\in L^p(\mathbb H^n)$ admits the decomposition
		\begin{equation}\label{eq:LP-reproducing}
			f=\sum_{j\in\mathbb Z}S_jf 	\qquad\text{in }L^p(\mathbb H^n).
		\end{equation}
		Moreover,
		\begin{equation}\label{eq:LP}
			\left\|	\left(\sum_{j\in\mathbb Z}|S_jf|^2\right)^{1/2}\right\|_{L^p(\mathbb H^n)}\leq C_p\|f\|_{L^p(\mathbb H^n)},
		\end{equation}
		where $C_p$ depends only on $p$ and is independent of
		the dimension $n$.
	\end{lemma}
		This will be used in the frequency-localized estimates
	for short variations. Since $\mathbb P_t$ is a symmetric diffusion semigroup as per Definition 3.2 in \cite{JR}, using \cite[Theorem 3.3]{JR} we obtain dimension--free variational estimates for the family $\{\mathbb P_t\}_{t>0,}$ more precisely, we have the following.
    \begin{theorem}
    \label{thm:dim-free:Poisson}
  For every $1<p<\infty$ and every $2<q<\infty$ there is a constant $C_{p, q}>0,$ independent of the dimension $n,$ such that 
\begin{align}\|V_{q}(\mathbb{P}_t f: t>0 )\|_{L^p(\Ha)}\leq C_{p, q}\|f\|_{L^p(\Ha)}.\label{dim-free-Poisson}\end{align}  
    \end{theorem}
    Theorem~\ref{thm:dim-free:Poisson} will play an important role in estimating long variations. We also record the dimension--free vector-valued estimate for the Hardy--Littlewood maximal function $\mathcal{M}$ from Ganguly--Ghosh \cite[Theorem 1.2]{GG}. 

 \begin{theorem}[\cite{GG}]
 \label{thm:vv:gg}
 Let $1<p, q<\infty.$ Then there exists a constant $C_{p,q}>0,$ independent of $n$, such that
\begin{align}
\label{vv:gg}
\big\|\big(\sum_{j}|\mathcal{M}f_{j}|^{q}\big)^{1/q}\big\|_{L^p(\Ha)}\leq C_{p, q}  \big\|\big(\sum_{j}|f_{j}|^{q}\big)^{1/q}\big\|_{L^p(\Ha)}.  \end{align}
 \end{theorem}
    
		\subsection{Nevo-Thangavelu spherical means on the Heisenberg group}
	\label{subsec:spherical-means}
	We now turn to the horizontal spherical means introduced
	by Nevo--Thangavelu \cite{NeT}. The maximal operators associated with these spherical means and their variants have been extensively studied; see, in particular, \cite{MS, NaT, Roos}. For $r>0$, let $\mu_r$ denote the normalized surface
	measure supported on the horizontal sphere
	\[	S_r=\{(w,0)\in\mathbb H^n:|w|=r\}.\]
	The corresponding spherical mean is defined by
	\begin{equation}\label{eq:defin}
		\begin{aligned}
			A_rf(z,t)=(f*\mu_r)(z,t)=
			\int_{S^{2n-1}}f\left(	z-r\omega,	t-\tfrac r2\operatorname{Im}(z\cdot\overline\omega)\right)
			d\mu(\omega),
		\end{aligned}
	\end{equation}
	where $\mu=\mu_1$ denotes normalized surface measure
	on the unit sphere in $\mathbb C^n$.
	
	Since $\mu_r$ is radial, its group Fourier transform
	is diagonal with respect to the Hermite projections.
	More precisely,
	\begin{equation}\label{eq:spherical-Fourier}
		\widehat{\mu_r}(\lambda)	=\sum_{k=0}^{\infty}
		R_k(\lambda,\mu_r)P_k(\lambda),
	\end{equation}
	where
	\begin{equation}\label{eq:spherical-multiplier}
	R_k(\lambda,\mu_r)=\frac{k!(n-1)!}{(k+n-1)!}\varphi_{k,\lambda}^{n-1}(r)=\psi^{n-1}_{k,\lambda}(r).
	\end{equation}
	Consequently,
	\begin{equation}\label{eq:spherical-operator-multiplier}
		\widehat{A_rf}(\lambda)	=	\widehat f(\lambda)	\sum_{k=0}^{\infty}
		R_k(\lambda,\mu_r)P_k(\lambda).
	\end{equation}
	\subsection{Hardy--Littlewood averages}
	\label{subsec:ball-averages}
		We equip $\mathbb H^n$ with the Kor\'anyi homogeneous norm
	\[	|(z,t)|
=	\left(|z|^4+16t^2\right)^{1/4}.\]
This makes $\He$ a space of homogeneous type. For $r>0$, we let 
	\[
	B_r=\left\{(z,t)\in\mathbb H^n:|(z,t)|<r
	\right\}\]
	denote the corresponding  Kor\'anyi ball of radius $r$ centred at the identity.
	
	The (centred) Hardy--Littlewood averaging operators associated with Kor\'anyi balls are defined by
	\begin{equation}\label{eq:HL-average}
		M_rf=f\ast b_r,
		\qquad
		b_r(z,t)=|B_r|^{-1}\mathbf 1_{B_r}(z,t),~(z,t)\in \He.
	\end{equation}
	The associated Hardy--Littlewood maximal operator is
	\[\mathcal Mf(z,t)	=\sup_{r>0}M_r|f|(z,t)\qquad (z,t)\in \He.
	\]
	As in the case of spherical means, the kernels $b_r$
	are radial. Hence their group Fourier transforms admit a
	spectral decomposition in terms of the Hermite projections. To describe the corresponding multipliers, we first note that
	\begin{equation}
		\label{eq:ball-decompo}
		B_r=\left\{(z,t)\in \He:|z|<r,\quad|t|<\frac14\sqrt{r^4-|z|^4}\right\}.
	\end{equation}
	We now set
	\[
	a_r(\rho)=	\frac14\sqrt{r^4-\rho^4},	\qquad 0\leq\rho<r.
	\]
Using the polar decomposition of the Lebesgue measure, we record the volume of $B_r$ as follows:
	\begin{equation}\label{eq:ball-volume}
		|B_r|	=\frac{|S^{2n-1}|}{2}	c_n r^{2n+2},
	\end{equation}
    \begin{equation}
        \label{def:c_n}
        c_n	=\int_0^1	u^{2n-1}\sqrt{1-u^4}\,du=\frac14 B\left(\frac n2,\frac32\right).
    \end{equation}
	Since $b_r$ is radial, the group Fourier transform takes the form
	\begin{equation}\label{eq:ball-group-multiplier}
		\widehat{b_r}(\lambda)=	\sum_{k=0}^{\infty}R_{k}(\lambda,b_r)P_k(\lambda),
	\end{equation}
	where
	\begin{equation}\label{eq:ball-multiplier-1}
		R_{k}(\lambda,b_r)=	\frac{k!(n-1)!}{(k+n-1)!}\int_{\mathbb C^n}b_r^\lambda(z)	\varphi_{k,\lambda}^{n-1}(z)\,dz,
	\end{equation}
	and the (Euclidean) inverse Fourier transform of $b_r$ in the central variable
	\begin{align*}
		b_r^\lambda(z)=|B_r|^{-1} \int_{-\infty}^\infty \mathbf 1_{B_r}(z,t) e^{i\lambda t}~dt.
	\end{align*}
	This then in view of \eqref{eq:ball-decompo} shows that for $\lambda\neq0$,
	\begin{align}
		\label{eq:ball-central-Fourier}
		b_r^\lambda(z)=|B_r|^{-1}\mathbf 1_{\{|z|<r\}}\int_{-a_r(|z|)}^{a_r(|z|)}e^{i\lambda t}~dt=|B_r|^{-1}\mathbf 1_{\{|z|<r\}}\frac{2\sin(\lambda a_r(|z|))}{\lambda}.
	\end{align}
	Now in order to simplify $R_k(\lambda, b_r)$, setting
	\begin{equation}\label{eq:ball-weight}
		\omega_n(u)	=
		c_n^{-1}u^{2n-1}\sqrt{1-u^4}
		\qquad 0<u<1,
	\end{equation}
	we first record that
	\[
	\int_0^1\omega_n(u)\,du=1.
	\]
	Substituting \eqref{eq:ball-central-Fourier} into
	\eqref{eq:ball-multiplier-1}, using polar coordinates,
	and making the change of variables $\rho=ru$, we then  obtain
	\begin{equation}\label{eq:ball-spectral-multiplier}
				R_{k}(\lambda, b_r)=\int_0^1\omega_n(u)\operatorname{sinc}	\left(\frac{\lambda r^2}{4}\sqrt{1-u^4}	\right)\psi_{k,\lambda}^{n-1}(ru)	\,du,
	\end{equation}
	where the function $\operatorname{sinc}$ is defined by 
	\[
	\operatorname{sinc}(s)=\frac{\sin s}{s},~~s\neq0,
	\qquad \operatorname{sinc}(0)=1.
	\]
	Moreover,  the group Fourier transform of the Hardy--Littlewood
	averages is given by
	\begin{equation}\label{eq:HL-Fourier}
		\widehat{M_rf}(\lambda)=\widehat f(\lambda)\sum_{k=0}^{\infty}	R_{k}(\lambda, b_r) P_k(\lambda).
	\end{equation}

	Finally, we record a representation of
	$M_r$ in terms of the Nevo-Thangavelu spherical means, which will be particularly useful in obtaining dimension-free estimates.
	
	For $a>0$, define the one-dimensional averaging operator
	in the central variable by
	\[
	T_af(z,t)	=	\frac1{2a}\int_{-a}^{a}f(z,t-s)\,ds.
	\]
	Since
	\[
	(T_af)^\lambda(z)
	=
	\operatorname{sinc}(\lambda a)f^\lambda(z),
	\]
	the multiplier identity
	\eqref{eq:ball-spectral-multiplier}
	is equivalent to
	\begin{equation}
		\label{eq:HL-spherical-central}
			M_rf	=\int_0^1	\omega_n(u)A_{ru}T_{\frac{r^2}{4}\sqrt{1-u^4}}f\,du.
	\end{equation}
	In particular, the Hardy--Littlewood average can be
	expressed as a weighted average of compositions
	of horizontal spherical means and central averages.
	\section{Dimension free Lipschitz estimate for Hardy-Littlewood averages}\label{dim-free-lip-est-sec}
	In this section we establish a dimension-free Lipschitz estimate for
	Hardy--Littlewood averages over Kor\'anyi balls. The key ingredient is a
	fixed-dimensional $L^p$ bound for the logarithmic derivative of horizontal
	spherical means. To obtain this estimate, we exploit the so-called  M\"uller--Seeger decomposition of the spherical means. We  then remove its dependence on the
	dimension by averaging over unitary rotations.  This then will play a crucial role in establishing the dimension-free Lipschitz estimates for $M_rf.$
	
	In what follows, we first describe the M\"uller--Seeger decomposition, for which, we follow \cite[Section~3]{MS}.
	\subsection{M\"uller--Seeger decomposition of the spherical means}
	\label{subsec:ms} We must point out that the decomposition is local on the horizontal unit sphere in nature, and the estimates in this subsection may depend on $n$.
First we identify $\mathbb C^n$ with $\mathbb R^{2n}$ for the local parametrization. In a sufficiently small neighbourhood of the north pole $e_{2n}$,
the unit sphere is parameterized as follows
\[
z_{2n}=\phi(z'),\qquad \phi(z')=\sqrt{1-|z'|^2}.
\]
In particular,
\[
\phi(0)=1,\qquad \nabla\phi(0)=0,\qquad D^2\phi(0)=-I_{2n-1},\qquad D^3\phi(0)=0.
\]
Using this parametrization, the localized part of $\mu$ can be thought of as  the distribution $\chi(z,t)\delta(z_{2n}-\phi(z'))\delta(t)$, where 
$\gamma_1\in C_c^\infty(\mathbb R^{2n-1})$ and
$\gamma_2\in C_c^\infty(\mathbb R^2)$ such that $\gamma_2$ is supported in a small neighborhood of $(1,0)$ in $\mathbb R^2$ and $\gamma_1$ is supported in a small neighbourhood around the origin.  Set $\chi(z,t)=\gamma_1(z')\gamma_2(z_{2n},t)$.
By Fourier inversion for the Dirac distribution,
\begin{equation}\label{diracFT}
	\mu^{loc}(z,t)=\frac{\chi(z,t)}{(2\pi)^2}
	\iint_{\mathbb R^2}
	e^{i\{\sigma(z_{2n}-\phi(z'))+\tau t\}}\,d\sigma\,d\tau.
\end{equation}
The above identity is understood in the sense of distributions.  Now 
the decomposition of \cite{MS} is obtained in two stages: first according
to the total frequency $(\sigma^2+\tau^2)^{1/2}$, and then according
to the size of the normal frequency $|\sigma|$ within each dyadic annulus.
Let $\zeta_0\in C_c^\infty(\mathbb R)$ be even, with $0\le\zeta_0\le1$,
$\zeta_0(s)=1$ for $|s|\le 1/2$ and $\zeta_0(s)=0$ for $|s|\ge1$.
Put
\[
\zeta_1(s)=\zeta_0(s/2)-\zeta_0(s),\qquad
\rho=(\sigma^2+\tau^2)^{1/2},\qquad
L_k=\left\lceil\frac{k}{3}\right\rceil-1\quad(k\ge1).
\]
We use the following cutoffs:
\begin{align*}
	\beta_0(\sigma,\tau)
	&=\zeta_0(\rho/2),\\
	\beta_{k,0}(\sigma,\tau)
	&=\zeta_1(2^{-k}\rho)\big(1-\zeta_0(2^{-k}\sigma)\big),\\
	\beta_{k,\ell}(\sigma,\tau)
	&=\zeta_1(2^{-k}\rho)\zeta_1(2^{\ell-k}\sigma),
	\qquad 1\le\ell<k/3,\\
	\widetilde\beta_k(\sigma,\tau)
	&=\zeta_1(2^{-k}\rho)\zeta_0(2^{L_k-k}\sigma).
\end{align*}
Here and below $\beta_{k,0}$ is treated as the $\ell=0$ member of the
family $\beta_{k,\ell}$.  It is now easy to check that
\[
\zeta_0(\rho/2)+\sum_{k\ge1}\zeta_1(2^{-k}\rho)=1,
\qquad
1-\zeta_0(2^{-k}\sigma)
+\sum_{\ell=1}^{L_k}\zeta_1(2^{\ell-k}\sigma)
+\zeta_0(2^{L_k-k}\sigma)=1
\]
which, in turn, shows that
\begin{equation}\label{eq:MS-partition}
	\beta_0+\sum_{k\ge1}\left(
	\beta_{k,0}+\sum_{1\le\ell<k/3}\beta_{k,\ell}
	+\widetilde\beta_k\right)=1.
\end{equation}
Note further the supports of  these three  families to understand the regions that they distinguish:
\begin{align*}
	\operatorname{supp}\beta_{k,0}:&\quad
	|\sigma|\asymp2^k,\quad |\tau|\lesssim2^k,\\
	\operatorname{supp}\beta_{k,\ell}:&\quad
	|\sigma|\asymp2^{k-\ell},\quad |\tau|\asymp2^k
	\quad(1\le\ell<k/3),\\
	\operatorname{supp}\widetilde\beta_k:&\quad
	|\sigma|\lesssim2^{k-L_k}\lesssim 2^{2k/3},
	\quad |\tau|\asymp 2^k.
\end{align*}
For $\vartheta\in\{\beta_0,\beta_{k,\ell},\widetilde\beta_k\}$, we write
\[
K_\vartheta(z,t)=\frac{\chi(z,t)}{(2\pi)^2} \iint_{\mathbb R^2}e^{i\{\sigma(z_{2n}-\phi(z'))+\tau t\}}
\vartheta(\sigma,\tau)\,d\sigma\,d\tau.
\]
We then abbreviate $K^0=K_{\beta_0}$,
$K^{k,\ell}=K_{\beta_{k,\ell}}$ ($0\le\ell<k/3$), and
$\widetilde K^k=K_{\widetilde\beta_k}$.
By \eqref{eq:MS-partition}, the localized measure is the distributional
sum of these kernels. Performing the construction on every spherical
patch and summing the corresponding kernels, we retain the notation
$K^0,K^{k,\ell},\widetilde K^k$ for the resulting kernels of the
full spherical measure. Thus, we obtain
\[
\mu=K^0+\sum_{k\ge1}
\left(K^{k,0}+\sum_{1\le\ell<k/3}K^{k,\ell}
+\widetilde K^k\right),
\]
in the sense of distributions. Now for a kernel $K$ and $r>0$, we  let
\begin{equation}
	\label{dilate}
	K_r(z,t)=r^{-Q}K(r^{-1}z,r^{-2}t),\qquad Q=2n+2.
\end{equation}
Consequently, since $A_rf=f*\mu_r$, we obtain
\begin{equation}\label{freq-decom}
		A_rf=f\ast K_r^0+\sum_{k\ge1}\left(
		f\ast K_r^{k,0}
		+\sum_{1\le\ell<k/3}f\ast K_r^{k,\ell}
		+f\ast \widetilde K_r^k\right).
\end{equation}
It is worth mentioning that all of these identities are initially distributional, and  the number of patches and their constants may depend on $n$, which will not affect the later dimension-free argument.

\subsection{Kernel estimates and  $L^p$-estimates for logarithmic derivatives of $A_r$ }
\label{subsec:MS-estimates}
For any kernel $K$, we  denote 
\[
\mathcal DK=[r\partial_r K_r]_{r=1}.
\]
We first recall the $L^2$ estimates of M\"uller--Seeger
\cite[(3.16), (3.18)]{MS}, specialized to our horizontal spherical
measure (i.e., with parameter $\Lambda=0$ in \cite{MS}).

\begin{theorem}
	\label{thm:MS-L2}
	For $n\ge2$, $k\ge1$ and $0\le\ell<k/3$,
	\begin{align}
		\|f*\mathcal DK^{k,\ell}\|_2
		&\le C_n2^{-\frac{2n-3}{2}k}2^{-\ell/2}\|f\|_2,
		\label{muller-est-1}\\
		\|f*\mathcal D\widetilde K^k\|_2
		&\le C_n2^{-\frac{2n-3}{2}k}2^{-k/6}\|f\|_2.
		\label{muller-est-2}
	\end{align}
	The constant $C_n$ may depend on $n$ but not on $k$ or $\ell$.
\end{theorem}
Next, we estimate those convolution operators by simply exploiting their kernel estimates. This complements the above $L^2$-bounds.
\begin{lemma}\label{lem:MS-L1}
	For each fixed $n\ge2$, uniformly in $k\ge1$ and $0\le\ell<k/3$,
	\begin{equation}
		\label{DK-est}
			\|\mathcal DK^{k,\ell}\|_{L^1(\mathbb H^n)}
		+\|\mathcal D\widetilde K^k\|_{L^1(\mathbb H^n)}
		\le C_n 2^k.
	\end{equation}
	Consequently, for every $1\le q\le\infty$,
	\begin{align}
		\|f*\mathcal DK^{k,\ell}\|_q
		&\le C_n2^k\|f\|_q,
		\label{kernel-L1}\\
		\|f*\mathcal D\widetilde K^k\|_q
		&\le C_n2^k\|f\|_q.
		\label{kernel-L1-2}
	\end{align}
\end{lemma}
\begin{proof}
	For any $K\in \{K^{k,\ell},\widetilde K^k: k\ge1, ~0\le\ell<k/3\}$, differentiating \eqref{dilate} gives
	\begin{align}
		r\partial_rK_r(z, t)=r^{-Q}\bigg(-Q\,K\left(\frac {z}{r},\frac{t}{r^2}\right)-\frac {z}{r}\cdot\nabla_{z} K\left(\frac{z}{r},\frac {t}{r^2}\right)-2\frac{t}{r^2}\,
		\partial_{t} K\left(\frac{z} {r},\frac {t}{r^2}\right)\bigg),
	\end{align} 
	which then implies
	\begin{equation}\label{eq:MS-differentiation}
		\mathcal DK(z,t)
		=-QK(z,t)-z\cdot\nabla_zK(z,t)-2t\,\partial_tK(z,t).
	\end{equation}
	We now estimate $\mathcal D K$ on a single spherical patch;
	summing the finitely many patch estimates merely changes $C_n$.
	Write $u=z_{2n}-\phi(z')$. Integration by parts in
	$(\sigma,\tau)$, together with the support conditions of the cutoffs,
	gives, for every $N>0$,
	\begin{equation}\label{eq:MS-pointwise}
		|K^{k,\ell}(z,t)|\le C_{N,n}\mathbf 1_{\supp\chi}(z,t)
		\frac{2^{k-\ell}2^k}
		{(1+2^{k-\ell}|u|+2^k|t|)^N},
		\qquad 0\le\ell<k/3.
	\end{equation}
	Similarly, differentiating with respect to $z$ and $t$, we  obtain
	\begin{equation}\label{eq:MS-gradient}
		|\nabla_z K^{k,\ell}(z,t)|+|\partial_tK^{k,\ell}(z,t)|
		\le C_{N,n}2^k\mathbf 1_{\supp\chi}(z,t)
		\frac{2^{k-\ell}2^k}
		{(1+2^{k-\ell}|u|+2^k|t|)^N}.
	\end{equation}
	For the other family of kernels $\widetilde K^k$ the corresponding
	bounds hold with $2^{k-\ell}$ replaced by $2^{k-L_k}$.
	As $\chi$ is supported on a fixed compact set, integration first in
	$u=z_{2n}-\phi(z')$ and then in $t$ yields
	\[
	\|K^{k,\ell}\|_1+
	\|\nabla_zK^{k,\ell}\|_1/2^k+
	\|\partial_tK^{k,\ell}\|_1/2^k\le C_n.
	\]
	Similarly, we can obtain the same bound for $\widetilde K^k$. Then,
	using \eqref{eq:MS-differentiation}, we deduce the   $L^1$ estimates \eqref{DK-est}.
	Finally, the convolution bounds \eqref{kernel-L1}--\eqref{kernel-L1-2}
	follow directly from Minkowski's inequality on $\mathbb H^n$.
\end{proof}

\begin{prop}
	\label{prop:fixed-dimensional-derivative}
	Let $n\ge2$ and
	$\frac{2n-1}{2n-2}<p<2n-1$. Then
	\begin{equation}\label{dim-dep}
		\sup_{r>0}\|r\partial_r A_rf\|_{L^p(\mathbb H^n)}
		\le C_{p,n}\|f\|_{L^p(\mathbb H^n)}.
	\end{equation}
\end{prop}

\begin{proof}
	Using a simple dilation argument, it is enough to prove the estimate for $[r\partial_{r}A_{r}f]_{r=1}.$  Now  differentiating
	the M\"uller--Seeger decomposition \eqref{freq-decom},
	we obtain
	\begin{align}\label{eq:MS-derivative-decomp}
			\left[r\partial_r A_rf\right]_{r=1}= f\ast D K^0
			+\sum_{k\geq1}\left(\sum_{0\leq\ell<k/3}f\ast D K^{k,\ell}
			+f\ast D\widetilde K^k
			\right).
	\end{align}
	Since $K^0$ is smooth and compactly supported,
	we immediately have
	\[
	\|f*D K^0\|_p\lesssim_n\|f\|_p.
	\]
	So, it remains to control the terms corresponding to
	$k\geq1$.
	
	Fix $1<p<\infty$, and set $	p_*=\max\{p,p'\}.$
	We now interpolate the $L^2$ estimate with the $L^1$
	estimate when $1<p\leq2$, and with the $L^\infty$
	estimate when $2\leq p<\infty$. 
	By 	the Riesz--Thorin interpolation theorem we obtain
	\begin{align*}
		\|f*D K^{k,\ell}\|_p\lesssim_{p,n}(2^k)^{1-\theta}
		\left(
		2^{-k(2n-3)/2}2^{-\ell/2}
		\right)^\theta\|f\|_p=C_{p,n}	2^{k\left(1-\frac{2n-1}{p_*}\right)}
		2^{-\ell/p_*}\|f\|_p,
	\end{align*}
	where $\theta$ satisfies $1/p=1-\theta+\theta/2$ for $1<p\leq2$, whereas $1/p=\theta/2$ when $2\leq p<\infty$. Therefore, in either case $\theta=2/p_*.$
	Consequently,
	\begin{align*}
		\sum_{k\geq1}\sum_{0\leq\ell<k/3}
		\|f*D K^{k,\ell}\|_p\lesssim_{p,n}	\sum_{k\geq1}
		2^{k\left(1-\frac{2n-1}{p_*}\right)}
		\left(\sum_{\ell\geq0}2^{-\ell/p_*}\right)	\|f\|_p.
	\end{align*}
	The right-hand side is finite precisely when
	\[
	p_*<2n-1,
	\]
	or equivalently,
	\[
	\frac{2n-1}{2n-2}<p<2n-1.
	\]
	
	The remaining kernels are treated similarly.
	Indeed, combining \eqref{muller-est-2} with
	\eqref{kernel-L1-2} and interpolating as above,
	we obtain
	\[
	\|f*D\widetilde K^k\|_p
	\lesssim_{p,n}
	2^{k\left(1-\frac{2n-1}{p_*}
		-\frac{1}{3p_*}\right)}\|f\|_p.
	\]
	In particular,
	\[
	\sum_{k\geq1}
	\|f*D\widetilde K^k\|_p
	\lesssim_{p,n}\|f\|_p
	\]
	throughout the aforementioned range of $p$.
	
 Now, combining these estimates with
	\eqref{eq:MS-derivative-decomp}, we conclude that
	\[
	\left\|\left[r\partial_r A_rf\right]_{r=1}
	\right\|_p
	\leq C_{p,n}\|f\|_p.
	\]
	Finally, for general $r$, define the $L^p$-isometry
	$U_r f(x)=r^{Q/p}f(\delta_rx),~x\in \He$. Using the fact that  $\delta_r$ is a group
	automorphism, we have
	\begin{equation}
		\label{eq:dilation-Lp-iso}
			A_r=U_{1/r}A_1U_r,
		\qquad r\partial_r A_r=U_{1/r}[s\partial_sA_s]_{s=1}U_r.
	\end{equation}
	In other words,  the operators $r\partial_r A_r$ are invariant under dilation via isometries, thereby showing that  the same bound holds uniformly for all $r>0$, proving \eqref{dim-dep}.
\end{proof}
Exploiting the rotational symmetry in the non-central variables, we next establish a dimension-free version of the preceding estimate. Since the ambient dimension plays an important role
in the argument, we shall temporarily write $\mu^{(n)}$
for the normalized surface measure on $S^{2n-1}$ and
$A_r^{(n)}$ for the corresponding spherical averaging
operator $A_r$ on $\mathbb H^n$. Thus,
\[
A_r^{(n)}f(z,t)
=
\int_{S^{2n-1}}
f\left(
z-r\omega,\,
t-\frac r2\operatorname{Im}(z\cdot\overline{\omega})
\right)
\,d\mu^{(n)}(\omega).
\]
As usual, we suppress the superscript $(n)$ from
both $\mu^{(n)}$ and $A_r^{(n)}$ whenever the
underlying dimension is clear from the context.

\begin{theorem}\label{dim-indep}
	For each $1<p<\infty,$ there exist  $m(p)\in \mathbb N$ and a
	constant $C_p>0$ such that, for all $n\ge m(p)$,
	\begin{equation}\label{eq:dimension-free-spherical-derivative}
		\sup_{r>0}\|r\partial_rA_r^{(n)}f\|_{L^p(\mathbb H^n)}
		\le C_p\|f\|_{L^p(\mathbb H^n)},
	\end{equation}
	where $C_p$ is independent of $n$.
\end{theorem}

\begin{proof}
	We first observe that the conditions
	\[	p\geq 2n-1\qquad\text{or}\qquad p\leq\frac{2n-1}{2n-2}
	\]
	can hold only for finitely many $n$, depending on $p$.
	Since the theorem concerns sufficiently large dimensions,
	we may therefore restrict ourselves to
	\[
	\frac{2n-1}{2n-2}<p<2n-1.
	\]
	
	To obtain a bound independent of $n$, we reduce the problem
	to a suitable fixed dimension. Choose an integer $m=m(p)\geq2$
	such that
	\[
	\frac{2m-1}{2m-2}<p<2m-1.
	\]
	Such an $m$ always exists for $1<p<\infty$.  More precisely, choose
	\begin{equation}
		\label{def:m(p)}
		m=m(p):=\left\lfloor\max\left\{\frac{p+1}{2},\frac{2p-1}{2(p-1)}\right\}\right\rfloor+1,
	\end{equation}
	We shall prove the desired estimate for every $n\geq m$.

	Let $n\geq m$ and identify the
	underlying measure space of $\mathbb H^n$ with
	$\mathbb C^m\times\mathbb C^{n-m}\times\mathbb R$. Accordingly, write $z=(z',z'')\in\mathbb C^m\times\mathbb C^{n-m}$, and identify $\mathbb H^m$ with the subgroup
	\[\big\{((z',0),t):z'\in\mathbb C^m,\ t\in\mathbb R\big\}\subset\mathbb H^n.
	\]
	We regard the normalized surface measure $\mu^{(m)}$
	on $S^{2m-1}$ as a measure on $\mathbb H^n$,
	supported on
	\[\big\{((w,0),0):w\in S^{2m-1}\big\}.	\]
	Convolution with $\mu_r^{(m)}$ then acts only in the
	$(z',t)$-variables. Indeed,
	\[(f*\mu_r^{(m)})(z,t)	=\int_{S^{2m-1}}f\left(	(z'-rw,z''),\,t-\frac r2\operatorname{Im}(z'\cdot\overline w)\right)\,d\mu^{(m)}(w).	\]
	Consequently, Proposition~\ref{prop:fixed-dimensional-derivative}
	and Fubini's theorem give
	\begin{equation}\label{eq:embedded-derivative}
		\sup_{r>0}
		\left\|r\partial_r(f*\mu_r^{(m)})\right\|_{L^p(\mathbb H^n)}
		\leq C_{p,m}\|f\|_{L^p(\mathbb H^n)}.
	\end{equation}
	Using  the rotational symmetry of the sphere, we know that averaging the rotations of $\mu_r^{(m)}$ recovers $\mu_r^{(n)}.$ Therefore, see \cite[Proof of Theorem {1.2}]{GG} for details, we can write 
	\begin{equation}\label{rotation}
		A_r^{(n)}f	=\int_{U(n)}	R_{\sigma^{-1}}\bigl((R_\sigma f)*\mu_r^{(m)}\bigr)\,d\sigma,
	\end{equation}
	where $d\sigma$ is the normalized Haar measure on $U(n)$.	
Therefore, differentiating \eqref{rotation} with respect to $r$, applying \eqref{eq:embedded-derivative}  with  Minkowski's inequality, we obtain, for
every $r>0$,
\begin{align*}
	\|r\partial_r A_r^{(n)}f\|_p	\leq
	\int_{U(n)}	\left\|r\partial_r\bigl((R_\sigma f)*\mu_r^{(m)}\bigr)
	\right\|_p\,d\sigma\leq C_{p,m}\int_{U(n)}\|R_\sigma f\|_p\,d\sigma
	=C_{p,m}\|f\|_p,
\end{align*}
where the last equality follows from the fact that
$R_\sigma$ is an $L^p$-isometry.
	Since $m$ depends only on $p$, the constant $C_{p,m}$
	is independent of the ambient dimension $n$.
	Taking the supremum over $r>0$ completes the proof.
\end{proof}

\subsection{Dimension free Lipschitz estimate}
\label{subsec:dimension-free-lipschitz}
We now establish a dimension-free Lipschitz estimate
for the Hardy--Littlewood averages associated with
Kor\'anyi balls.
\begin{theorem}
	\label{main:lip:thm}
	Let $1<p<\infty$. There exists a constant $B_p>0$,
	independent of $n\geq 1$, such that for all $0<r<s$,
	\begin{equation}\label{eq:log-Lipschitz}
		\|M_sf-M_rf\|_{L^p(\mathbb H^n)}
		\le B_p\log(s/r)\|f\|_{L^p(\mathbb H^n)}.
	\end{equation}
	In particular, for every $r,h>0$,
	\begin{equation}\label{main:lip}
		\|M_{r+h}f-M_rf\|_{L^p(\mathbb H^n)}
		\le B_p\frac{h}{r}\|f\|_{L^p(\mathbb H^n)}.
	\end{equation}
	Here, in fact, $B_p=\max\{C_p+4,\,4m(p)\}$, where $C_p$ is the dimension-free constant obtained in Theorem~\ref{dim-indep}, and $m(p)$ as in \eqref{def:m(p)}.
\end{theorem}

The key step in proving this theorem is a uniform
$L^p$-bound for the radial derivative of $M_r$, analogous
to the estimate for spherical averages obtained in
Theorem~\ref{dim-indep}.
\begin{prop}
	\label{prop:dimension-free-ball-derivative}
	Let $1<p<\infty$. Then for any $f\in L^p(\He)$, 
	\begin{equation}\label{eq:dimension-free-ball-derivative}
		\|r\partial_rM_rf\|_{L^p(\mathbb H^n)}
		\leq B_p\|f\|_{L^p(\mathbb H^n)}.
	\end{equation}
	Here  $B_p:=\max\{C_p+4,\,4m(p)\}$ where $C_p$ is the dimension-free constant obtained in Theorem~\ref{dim-indep}, and $m(p)$ as in \eqref{def:m(p)}.
\end{prop}

\begin{proof}
	We first consider the case $n\geq m$, where $m=m(p)$ is as in \eqref{def:m(p)}.
	Recall from \eqref{eq:HL-spherical-central} that
	\begin{equation}\label{eq:ball-mixture-used}
		M_rf=	\int_0^1 \omega_n(u)A_{ru}T_{a(r,u)}f\,du,\qquad
		a(r,u)=\frac{r^2}{4}\sqrt{1-u^4},
	\end{equation}
	where
	\[
	\omega_n(u)= c_n^{-1}u^{2n-1}\sqrt{1-u^4},	\qquad \int_0^1  \omega_n(u)~du=1.
	\]
	
	We also recall that the central averaging operators
	$T_a$ are $L^p$-contractions. Moreover, direct
	differentiation gives
	\[	a\partial_aT_af(z,t)=\frac{f(z,t-a)+f(z,t+a)}{2}-T_af(z,t),
	\]
	and hence
	\begin{equation}\label{eq:central-derivative-bound}
		\|a\partial_aT_af\|_p
		\leq2\|f\|_p,
		\qquad a>0.
	\end{equation}
	
	Now let $f\in \mathcal S(\He)$. Since
	$r\partial_ra(r,u)=2a(r,u)$, differentiating
	\eqref{eq:ball-mixture-used} with respect to $r$
	yields
	\begin{equation}\label{eq:ball-chain-rule}
			r\partial_rM_rf	=\int_0^1 \omega_n(u)\Big([s\partial_sA_s]_{s=ru}T_{a(r,u)}f+2A_{ru}[a\partial_aT_a]_{a=a(r,u)}f
			\Big)\,du.
	\end{equation}
	Using Minkowski's inequality, Theorem~\ref{dim-indep},
	and the fact that $A_s$ and $T_a$ are
	$L^p$-contractions, we obtain
	\begin{align}
		\label{final:1}
		\|r\partial_rM_rf\|_p\leq
		\int_0^1\omega_n(u)\Big(
		C_p\|T_{a(r,u)}f\|_p
		+2\|\left.(a\partial_aT_a)\right|_{a=a(r,u)}
		f\|_p	\Big)\,du\leq(C_p+4)\|f\|_p.
	\end{align}
	Here $C_p$ is the dimension-free constant from
	Theorem~\ref{dim-indep}.
	
	It remains to consider the finitely many dimensions
	$1\leq n<m(p)$. In this case, we use a direct argument
	using  Kor\'anyi spherical means.
Recall that the homogeneous polar decomposition of the Haar measure on $\He$ yields
	\[
	M_rf=\frac{Q}{r^Q}\int_0^r	s^{Q-1} A^{\mathcal K}_sf\,ds,
	\]
	where $A^{\mathcal K}_s$ denotes convolution with the
	normalized Radon measure on the Kor\'anyi
	sphere of radius $s$ induced from the Haar measure.  Differentiating, we obtain
    \begin{equation}
        \label{direct-derivative-Mr}
        r\partial_rM_rf	=	Q(A^{\mathcal K}_rf-M_rf).
    \end{equation}
	Since both $A^{\mathcal K}_r$ and $M_r$ are	$L^p$-contractions, we immediately have 
	\[	\|r\partial_rM_rf\|_p\leq 2Q\|f\|_p\leq4m(p)\|f\|_p.
	\]
	Combining the two cases, we conclude that
	\eqref{eq:dimension-free-ball-derivative} holds
	for every $n\geq1$, with
	\[
	B_p=\max\{C_p+4,\,4m(p)\}.
	\]
	The general case is followed by a standard density argument. 
\end{proof}
 With the above estimates at our disposal, we now complete the proof of Theorem~\ref{main:lip:thm}. 
\begin{proof}[Proof of Theorem~\ref{main:lip:thm}]
	For $0<r<s$, note that the fundamental theorem of calculus yields
	\begin{align*}
		\|M_sf-M_rf\|_p=
		\left\|\int_r^s t\partial_tM_tf\,\frac{dt}{t}\right\|_p\leq
		\int_r^s\|t\partial_tM_tf\|_p\,\frac{dt}{t} 
	\end{align*}
	This then, in view of Proposition~\ref{prop:dimension-free-ball-derivative}, implies that 
	\begin{align*}
		\|M_sf-M_rf\|_p\leq	B_p\log(s/r)\|f\|_p,
	\end{align*}
	which proves \eqref{eq:log-Lipschitz}. 
	Taking $s=r+h$ and using
	$\log(1+h/r)\leq h/r$, we obtain
	\eqref{main:lip}, completing the proof of the theorem.
\end{proof}
	\section{Spectral estimates}\label{spectral-est-sec}
    This section is devoted to establishing spectral estimates associated with Hardy--Littlewood averaging operators. More precisely, we obtain suitable bounds for the eigenvalues $R_k(\lambda,b_r)$ of the operator-valued Fourier transform $\widehat{b_r}(\lambda):$ (See \eqref{eq:ball-group-multiplier})
    \[\widehat{b_r}(\lambda)=\sum_{k=0}^{\infty}
       R_k(\lambda,b_r)P_k(\lambda),\qquad \lambda\neq0.\]
The important point is to establish bounds that are uniform in the spectral parameters $k$ and $\lambda$, as well as in the radius $r$, while carefully tracking the dependence on the dimension parameter $n.$ This will be crucial in obtaining dimension-free estimates in our subsequent analysis.

\begin{lemma}
There exists an absolute constant $C$ such that for all $n\geq 1$, $k\geq 0$, $\lambda\neq0$, and  $r>0$, 
\begin{equation}\label{eq:R-low-frequency}
\left|1-R_k(\lambda,b_r)\right|
\leq C\min\left\{1,\,
\frac{(2k+n)|\lambda|r^2}{n}\right\}.
\end{equation}    
\end{lemma}
\begin{proof}
In view of the integral expression \eqref{eq:ball-spectral-multiplier} of $R_k(\lambda, b_r)$, it follows that
\begin{align}
\left|1-R_k(\lambda,b_r)\right|&\leq \int_{0}^{1}\omega_n(u) \big|\psi^{n-1}_{k,\lambda}(ru)~\operatorname{sinc}\!\big(
\tfrac{\lambda r^2}{4}\sqrt{1-u^4}
\big)-1\big|\, du \nonumber \\ &\leq \int_{0}^{1}\omega_n(u)\left( \big|\psi^{n-1}_{k,\lambda}(ru)-1\big|+\big|\operatorname{sinc}\!\big(
\tfrac{\lambda r^2}{4}\sqrt{1-u^4}
\big) -1\big|\right)\, du    
\end{align}
where in the last inequality we have used $|\operatorname{sinc}(s)|\leq 1.$

 To estimate the first term, recall from (\ref{def:lag-psi}) that 
    \[ \psi_k^{n-1}(s)= \frac{\Gamma(k+1)\Gamma(n)}  {\Gamma(k+n)}
 \, L_k^{n-1}\!\left(\tfrac{s^2}{2}\right)e^{-s^2/4},\quad \psi_{k,\lambda}^{n-1}(s)=\psi_{k}^{n-1}\big(s\sqrt{|\lambda|}\big),~~s>0.\]
 Now, using the Laguerre differentiation formula (see \cite[1.1.49]{TH1})
 \[\frac{d}{ds}L_k^{\alpha}(s)=-L_{k-1}^{\alpha+1}(s)\]
 we see that 
 $$\frac{d}{ds}L_k^{n-1}\!\left(\tfrac{s^2}{2}\right)
=-s L_{k-1}^{n}\!\left(\tfrac{s^2}{2}\right).$$
Consequently, using the definition of Laguerre functions of general type \eqref{def:lag-psi}, we derive
\begin{align}
\label{deriv:formula}
\frac{d}{ds}\psi_k^{n-1}(s)=  -\tfrac{s}{2}\psi_k^{n-1}(s)-\frac{ks}{n}\psi_{k-1}^{n}(s),\quad k\geq 1, 
\end{align}
with the understanding that for $k=0$, the second term is zero.
Now since $|\psi_k^\alpha(s)|\leq1$ for $\alpha\geq0$, it follows from \eqref{deriv:formula} that
		\[\left|\frac{d}{ds}\psi_k^{n-1}(s)\right|\leq\frac{2k+n}{2n}s.
		\]
Consequently, using $\psi_k^{n-1}(0)=1$, by mean value theorem
we conclude that 
	\[\left|\psi_k^{n-1}(s)-1\right|\leq
		\frac{2k+n}{4n}s^2.\]
        Recalling that $\psi_{k,\lambda}^{n-1}(ru)=\psi_k^{n-1}(ru\sqrt{|\lambda|})$, we obtain
\begin{align}
\big|\psi^{n-1}_{k,\lambda}(ru )-1\big|\leq \frac{r^2 |\lambda|(2k+n)}{2n},   
\end{align}
which then implies 
$$\int_{0}^{1}\omega_n(u)  \big|\psi^{n-1}_{k,\lambda}(ru)-1\big|\, du\leq  \frac{r^2 |\lambda|(2k+n)}{n}.$$ 
For the second term, using the elementary estimate $$|\operatorname{sinc}(y)-1|\leq \tfrac{|y|}{2},\quad y\in \mathbb R,$$ we get
$$\int_{0}^{1} \omega_n(u)\big|\operatorname{sinc}\,\big(
\tfrac{|\lambda| r^2}{4}\sqrt{1-u^4}
\big) -1\big|\, du\leq \frac{|\lambda| r^2}{8}\int_0^1\omega_n(u)\sqrt{1-u^4}\,du\leq  \frac{r^2 |\lambda|(2k+n)}{n},$$
where in the last inequality we have used the observation that the last integral is bounded by $1$. 
Combining these two estimates above, we conclude that
	\[|1-R_k(\lambda,b_r)|\leq
		C\frac{(2k+n)|\lambda|r^2}{n}.
		\]
        which, along with the trivial bound $|R_k(\lambda,b_r)|\leq 1$, completes the proof of \eqref{eq:R-low-frequency}.
\end{proof}
We now establish the following high-frequency estimate. 
\begin{lemma}
\label{decay:R}
For $n\geq3$, $k\geq0$, $\lambda\in\mathbb R^*$ and $r>0$,
\begin{equation}\label{eq:R-high-frequency}
\left|R_k(\lambda,b_r)\right|
\leq
C\min\left\{
1,\,
\frac{n}{(2k+n)|\lambda|r^2}
\right\},
\end{equation}
where $C$ is an absolute constant independent of all the parameters involved.
\end{lemma}
As is clear from the integral expression \eqref{eq:ball-spectral-multiplier} of $R_k(\lambda, b_r)$, the proof requires suitable pointwise estimates for the Laguerre functions appearing in the integral. But the available estimates (See Lemma~\ref{lemma:est-psi-usual}) do not directly provide the uniformity in the dimension parameter $n$, which is essential in our context. We, therefore, establish the following estimate, keeping careful
track of the dependence on $n$ as well as the other parameters. 
\begin{lemma}
\label{lemma:laguerre}
For $n\ge4$, there exists an absolute constant $C>0$ such that for all $k\geq 0$ and $s>0$,
\begin{align}
\label{final:psi}
|\psi_k^{n-1}(s)|
\leq C
\left(
\frac{(2k+n)s^2}{n}
\right)^{-5/4}.
\end{align}    
\end{lemma}
\begin{proof}
Note that the main difficulty is to obtain the estimate with a constant independent of $n$, which, in fact, enters the Laguerre
functions through their type $n-1$. Our approach is to use estimates of Laguerre functions of fixed type $2$ along with the connection formula for Laguerre polynomials to
transfer these bounds to type $n-1$. This will allow us to
keep track of the dependence on $n$ throughout the argument.

To begin with, from Lemma~\ref{lemma:est-psi-usual}, for the convenience of the reader, we record the following estimate of the normalised Laguerre function of type $2:$ with $\nu=4j+6$ we have
\begin{align}
|\psi_j^2(s)|
\leq C
\frac{s^{-2}}{\bigl((j+1)(j+2)\bigr)^{1/2}}
\begin{cases}
\displaystyle \frac{s^2 \nu}{2},
&
0\le \frac{s^2 }{2}\le \frac1{\nu},
\\[2mm]
\displaystyle
\left(\frac{s^2\nu}{2}\right)^{-1/4},
&
\frac1{\nu}\le \frac{s^2}{2}\le \frac{\nu}{2},
\\[2mm]
\displaystyle
\nu^{-1/4}
\left(
\nu^{1/3}
+
\left|\nu-\frac{s^2}{2}\right|
\right)^{-1/4},
&
\frac{\nu}{2}\le \frac{s^2}{2}\le \frac{3\nu}{2},
\\[2mm]
\displaystyle
e^{-\gamma s^2/2},
&
\frac{s^2}{2}\ge \frac{3\nu}{2},
\end{cases}
\label{estimate-veluma}
\end{align}
where the constant $C$ is independent of $j$ and $s.$

To pass from type $2$ to type $n-1$, we use the Laguerre connection formula \cite[(1.1.51)]{TH1}
\begin{align}
\label{connect:formula}
L_k^{\alpha+\beta+1}(s)
=\sum_{j=0}^k A_{k-j}^{\alpha}L_j^\beta(s),\qquad A_k^\alpha
=\frac{\Gamma(k+\alpha+1)}
     {\Gamma(k+1)\Gamma(\alpha+1)}.
\end{align}
By taking $\alpha=n-4$ and $\beta=2$ in the above formula, it follows that
		\begin{equation}\label{rel:1}
			\psi_k^{n-1}(s)	=\sum_{j=0}^k B(k,j,n)\psi_j^2(s),
		\end{equation}
where the coefficients are given by 
\begin{equation}\label{bks}
B(k,j,n)=A_{k-j}^{n-4}\frac{\Gamma(k+1)\Gamma(n)}{\Gamma(k+n)}\frac{\Gamma(j+3)}{\Gamma(j+1)\Gamma(3)}.
\end{equation}
First note that the coefficients are nonnegative and satisfy
		\begin{equation}\label{eq:sum-coeff}
			\sum_{j=0}^k B(k,j,n)=1,
		\end{equation}
as simply follows by setting $s=0$ in \eqref{rel:1}.
We then estimate these coefficients. For this, we set  $d(n,k):=n/(k+n)$. First note that for $n=4$, we have the explicit formula
\[	B(k,j,4)=\frac{3(j+1)(j+2)}{(k+1)(k+2)(k+3)},
		\]
which then directly implies 
\begin{equation}
\label{eq:B-basic-bound}
    B(k,j,4)\leq C d(4,k)^3(j+1)(j+2).
\end{equation}
Next for $n\geq 5$, we claim that
\begin{equation}\label{bk:1}
	B(k,j,n)\leq Cd(n,k)^3(j+1)(j+2)e^{-cd(n,k) j},
			\qquad 0\leq j\leq k,
\end{equation}
with absolute constants $C,c>0$.
Using \eqref{bks} and \eqref{connect:formula}, a simple calculation yields
\begin{align*}
\Gamma(3) B(k,j,n)
&=
\frac{\Gamma(k-j+n-3)}
     {\Gamma(k-j+1)\Gamma(n-3)}
\frac{\Gamma(k+1)\Gamma(n)}
     {\Gamma(k+n)}
\frac{\Gamma(j+3)}
     {\Gamma(j+1)}
\\
&=
\frac{(k+n-j-4)!\,k!}
     {(k+n-1)!\,(k-j)!}
\frac{(n-1)!}{(n-4)!}
\frac{(j+2)!}{j!}
\\
&=
\left(
\prod_{\ell=0}^{j-1}
\frac{k-\ell}{k+n-4-\ell}
\right)
\frac{
(n-1)(n-2)(n-3)(j+2)(j+1)
}{
(k+n-1)(k+n-2)(k+n-3)
}.
\end{align*}
Now the product in the last expression can be estimated as follows: 
\[
\frac{k-\ell}{k+n-4-\ell}=
1-\frac{n-4}{k+n-4-\ell}\le
1-\frac{n-4}{k+n-4},
\]
which, together with the observation that 
$$\frac{n-4}{k+n-4}\geq \frac{n}{5(k+n)}=\frac15 d(n,k)\qquad(n\geq 5)$$
yields 
\begin{align}
B(k,j,n)
&\leq C
\left(
\prod_{\ell=0}^{j-1}
\left(
1-\tfrac15 d(n,k)
\right)
\right)
d(n,k)^3(j+2)(j+1)\nonumber \\ &\leq C e^{-\tfrac15 d(n,k)j}d(n,k)^3(j+2)(j+1),
\end{align}
thereby, establishing \eqref{bk:1} for $n\geq 5.$ 

We now use this bound and the connection formula \eqref{rel:1} to estimate $\psi^{n-1}_k.$  In view of \eqref{rel:1},
we split the sum into four parts,
\[
|\psi_k^{n-1}(s)|
\leq I_1+I_2+I_3+I_4,\]
where
	\[	I_\ell=\sum_{j\in R_\ell}
	B(k,j,n)|\psi_j^2(s)|,\qquad 1\leq\ell\leq4,
		\]
		and the index sets are defined  by
		\begin{align*}
			R_1&=\left\{0\leq j\leq k:	s^2\leq\frac{2}{\nu}	\right\},\\
			R_2&=\left\{0\leq j\leq k:\frac{2}{\nu}<s^2\leq\nu\right\},\\
			R_3	&=\left\{0\leq j\leq k:\nu<s^2\leq3\nu	\right\},\\
			R_4&=\left\{0\leq j\leq k:	s^2>3\nu\right\}.
		\end{align*}
Notice that these are precisely the four regions appearing
in the estimate \eqref{estimate-veluma} of $\psi^2_j.$ We now estimate each term separately.

\textit{Estimate of $I_1$:}
In the first region $R_1$, recalling that $\nu=4j+6$, 
	$s^2\leq2/\nu$ implies
	$j+1\leq Cs^{-2}$. Therefore,
	\begin{align*} 
    I_1\leq C\,d(n,k)^3\sum_{\substack{0\leq j\leq k\\ j+1\leq Cs^{-2}}}(j+1)^2\leq C\,d(n,k)^3s^{-6}.
	\end{align*}
    Consequently,  we obtain
	\begin{equation}
		\label{I1-final}
		I_1	\leq C\left(\frac{s^2}{d(n,k)}\right)^{-5/4}.
	\end{equation}
\textit{Estimate of $I_2$:}
In the second region, the estimate \eqref{estimate-veluma}  yields
\begin{align*}
	|\psi_j^2(s)|\leq C\frac{s^{-2}}{\sqrt{(j+1)(j+2)}}(s^2\nu)^{-1/4}\leq Cs^{-5/2}(j+1)^{-5/4}.
\end{align*}
Consequently,
\begin{equation}\label{I2-est-1}
I_2\leq Cs^{-5/2}\sum_{j=0}^kB(k,j,n)(j+1)^{-5/4}.
\end{equation}
We now claim that
	\begin{equation}\label{eq:B-weight-sum}
	\sum_{j=0}^kB(k,j,n)(j+1)^{-5/4}\leq C\,d(n,k)^{5/4}.
		\end{equation}
For $n=4$, this follows immediately from the bound \eqref{eq:B-basic-bound}  of $B(k,j,4)$. Indeed, 
\begin{align*}
\sum_{j=0}^kB(k,j,4)(j+1)^{-5/4}
\leq C\,d(4,k)^3
\sum_{j=0}^k(j+1)^{3/4}
\leq C\,d(4,k)^3(k+1)^{7/4}
\leq C\,d(4,k)^{5/4},
		\end{align*}
Next, for $n\geq5$, \eqref{bk:1} gives
\begin{align*}
	\sum_{j=0}^kB(k,j,n)(j+1)^{-5/4}
	\leq C\,d(n,k)^3	\sum_{j=0}^{\infty}	(j+1)^{3/4}e^{-d(n,k)j/5},
\end{align*}
which, then, in view of the elementary estimate
	\[
	\sum_{j=0}^{\infty}(j+1)^{3/4}e^{-tj/5}\leq Ct^{-7/4},\qquad 0<t\leq1.
	\]
yields
\begin{align*}
    \sum_{j=0}^kB(k,j,n)(j+1)^{-5/4}\leq C\,d(n,k)^3d(n,k)^{-7/4}=C\,d(n,k)^{5/4},
\end{align*}
which proves our claim \eqref{eq:B-weight-sum}. Now substituting \eqref{eq:B-weight-sum} into \eqref{I2-est-1}, we conclude that
		\begin{equation}\label{I2-final}
	I_2	\leq C\,d(n,k)^{5/4}s^{-5/2}=C\left(\frac{s^2}{d(n,k)}\right)^{-5/4}.
		\end{equation}
\textit{Estimate of $I_3$:} In this region $\nu<s^2\leq3\nu$, 
$j+1$ and $s^2$ are comparable with	absolute constants. In this case, for $n\geq 5$, the corresponding estimate \eqref{estimate-veluma} of $\psi^2_j$ together with the estimate \eqref{bk:1} of $B(k,j,n)$ yields
\begin{align*}
    I_3\leq C d(n,k)^3s^{-2} \sum_{\substack{0\leq j\leq k\\	\nu<s^2\leq3\nu}} \frac{(j+1)(j+2)}
     {\bigl((j+1)(j+2)\bigr)^{1/2}}
e^{-\frac{n}{5(k+n)}j}
\nu^{-1/4}\left(\nu^{1/3}+\left|\nu-\frac{s^2}{2}\right|\right)^{-1/4}.
\end{align*}
Recalling that $\nu=4j+6$, and subsequently observing that 
\[
s^2\leq3(4j+6)	\quad\Longrightarrow\quad j\geq\frac{s^2}{12}-\frac32,
\]
we deduce that 
\begin{align*}
    I_3\leq C\,d(n,k)^3e^{-c\,d(n,k)s^2}s^{-1/2}
			\sum_{\substack{0\leq j\leq k\\	\nu<s^2\leq3\nu}}
			\left(	1+\left|4j+6-\frac{s^2}{2}\right|
			\right)^{-1/4}.
\end{align*}
Note that the last sum is bounded independently of
$n$ and $k$. Indeed, the indices in the sum satisfy
$j+1\leq Cs^2$, and whence
		\begin{align*}
\sum_{\substack{0\leq j\leq k\\ \nu<s^2\leq3\nu}}\left(	1+\left|4j+6-\frac{s^2}{2}\right|\right)^{-1/4}\leq C\sum_{\ell<Cs^2}(1+\ell)^{-1/4}\leq Cs^{3/2}.
		\end{align*}
We therefore obtain
	\begin{equation*}
		I_3\leq C\,d(n,k)^3s\,e^{-c\,d(n,k)s^2}
    \end{equation*}
Then rewriting
\[
d(n,k)^3s=\left(\frac{s^2}{d(n,k)}\right)^{-5/4}\left(d(n,k)s^2\right)^{7/4}
\]
and using
		\[
		\sup_{t>0}t^{7/4}e^{-ct}<\infty,
		\]
for $n\geq 5$, we conclude that
\[
I_3\leq C\left(\frac{s^2}{d(n,k)}\right)^{-5/4}.
\]        
Now for $n=4$, using the bound \eqref{eq:B-basic-bound} for $B(k,j,4)$ and the same argument as above, we have 
\[
I_3\leq C\,d(4,k)^3s.
\]
But since $j\leq k$ and $s^2\leq3(4j+6)$ in this region,
\[
d(4,k)s^2\leq\frac{4(12k+18)}{k+4}\leq C.
\]
Consequently,
\begin{align*}
I_3 \leq C\left(\frac{s^2}{d(4,k)}\right)^{-5/4}\left(d(4,k)s^2\right)^{7/4}
	\leq C \left(\frac{s^2}{d(4,k)}\right)^{-5/4}.
\end{align*}
Combining the two cases, we have proved for $n\geq 4$ that
\begin{equation}\label{I3-final}
	I_3 \leq C \left(\frac{s^2}{d(n,k)}\right)^{-5/4}.
\end{equation}
\textit{Estimate of $I_4$:} Finally, in the region $R_4$ where $s^2>3\nu$, the last estimate in \eqref{estimate-veluma} yields
\begin{align*}
    I_4\leq C s^{-2}e^{-\gamma s^2/2}\sum_{\substack{0\leq j\leq k\\ 3(4j+6)<s^2}} B(k,j,n) \left((j+1)(j+2)\right)^{-1/2}.
\end{align*}
Since $s^2>3\nu=3(4j+6)$, the exponential decay present in the last expression together with $d(n,k)\leq 1$, immediately implies 
$$I_4\leq C \left(\frac{s^2}{d(n,k)}\right)^{-5/4}.$$
Combining this with the estimates \eqref{I1-final},\eqref{I2-final}, and \eqref{I3-final}, for $n\geq 4$, we obtain 
$$|\psi^{n-1}_k(s)|\leq C \left(\frac{s^2}{d(n,k)}\right)^{-5/4}$$
Finally, since $(2k+n)s^2/n\leq 2s^2/d(n,k),$
we conclude that
\[
|\psi_k^{n-1}(s)|\leq C\left(\frac{(2k+n)s^2}{n}\right)^{-5/4},
\]
where the constant $C$ is independent of $n,k$ and $s$. This completes the proof of \eqref{final:psi}.        
\end{proof}

 \begin{proof}[Proof of Lemma~\ref{decay:R}] First we consider the case $n\geq 4.$ In view of the integral representation \eqref{eq:ball-spectral-multiplier} of $R_k(\lambda, b_r)$, using \eqref{final:psi} and $|\operatorname{sinc}(\cdot)|\le1$, we get
\begin{align*}
|R_k(\lambda,b_r)|
&\leq C
\int_0^1\omega_n(u)
\left(
\frac{(2k+n)r^2u^2|\lambda|}{n}
\right)^{-5/4}
\,du\\
&=\left(
\frac{(2k+n)r^2|\lambda|}{n}
\right)^{-5/4}
c_n^{-1}
\int_0^1
u^{2n-1-\frac52}\sqrt{1-u^4}\,du
\end{align*}
Using the substitution $v=u^4$, the last integral can be calculated as follows: 
\begin{align*}
\int_0^1
u^{2n-1-\frac52}\sqrt{1-u^4}\,du=
\frac14
\int_0^1
v^{\frac n2-\frac58-1}(1-v)^{1/2}\,dv=
\frac14
B\!\left(
\frac n2-\frac58,\frac32
\right).
\end{align*}
Recalling $c_n$ from \eqref{def:c_n}, we then obtain 
\begin{align*}
    |R_k(\lambda,b_r)|\leq C \left(
\frac{(2k+n)r^2|\lambda|}{n}
\right)^{-5/4}
\frac{
B\!\left(\frac n2-\frac58,\frac32\right)
}{
B\!\left(\frac n2,\frac32\right)
}.
\end{align*}
Finally, using the standard formula of beta function in terms of gamma functions, we observe that
\begin{equation}
\frac{
B\,\left(\frac n2-\frac58,\frac32\right)
}{
B\,\left(\frac n2,\frac32\right)
}=\frac{
\Gamma\!\left(\frac n2-\frac58\right)
\Gamma\!\left(\frac n2+\frac32\right)
}{
\Gamma\!\left(\frac n2\right)
\Gamma\!\left(\frac n2-\frac58+\frac32\right)
},
\label{gamm2}
\end{equation}
which is bounded by an absolute constant independent of $n$ as follows from Stirling's formula for gamma function (See for instance \cite[5.6.1,~Chapter~5]{OM}) .   Thus,
\begin{align}
\label{eq:Rk-bound-n4}
|R_k(\lambda,b_r)|
\leq C
\left(
\frac{(2k+n)r^2|\lambda|}{n}
\right)^{-5/4}.
\end{align}
It remains to consider $n=3.$ In this case, it follows from \eqref{estimate-veluma} that the normalised Laguerre functions of fixed type satisfy
\[
|\psi_k^2(s)|\leq C\min\left\{1,\frac{1}{(k+1)s^2}\right\},\qquad s>0,
\]
with an absolute constant $C$.
Consequently, using \eqref{eq:ball-spectral-multiplier}, we see that 
\begin{align*}
	|R_k(\lambda,b_r)|\leq\frac{C}{(k+1)|\lambda|r^2}\int_0^1\omega_3(u)u^{-2}\,du
	\leq C\frac{3}{(2k+3)|\lambda|r^2}.
\end{align*}
Combining this and \eqref{eq:Rk-bound-n4} with the elementary bound $|R_k(\lambda,b_r)|\leq 1$, completes the proof of \eqref{eq:R-high-frequency}.
 \end{proof}
\begin{lemma}
\label{derivative-Rk-lemma}
There exists a constant $C>0,$ independent of dimension $n, k, r, \lambda$ such that
\begin{align}
\label{derivative-Rk-final}
\left|r\partial_rR_k(\lambda,b_r)\right|
\leq C \min\left\{
\frac{(2k+n)|\lambda|r^2}{n},\,1
\right\}.\end{align}
\end{lemma}

\begin{proof}
Recalling that $\psi^{n-1}_{k,\lambda}(s)=\psi^{n-1}_{k}(s\sqrt{|\lambda|})$, differentiating the integral expression \eqref{eq:ball-spectral-multiplier} we get 
\begin{align}
\label{derivative-Rk-breaking}
r\partial_rR_k(\lambda,b_r)&=
\int_0^1
(r \sqrt{|\lambda|}\,u) (\psi_k^{n-1})'(r\sqrt{|\lambda|}\,u)\,
\operatorname{sinc}\!\left(
\frac{\lambda r^2}{4}\sqrt{1-u^4}
\right)\omega_n(u)\, du\nonumber \\
&+\int_0^1
 (\psi_k^{n-1})(r\sqrt{|\lambda|}\,u)\,
 \left(
\tfrac{\lambda r^2}{2}\sqrt{1-u^4}
\right)\operatorname{sinc}'\!\left(
\tfrac{\lambda r^2}{4}\sqrt{1-u^4}
\right)\omega_n(u)\, du.
\end{align}

To estimate these two integrals, we need the following derivative estimates of $\psi^{n-1}_k$ and $\operatorname{sinc}.$  First, note that the derivative identity \eqref{deriv:formula} and $|\psi_j^\alpha|\leq1$ give, for any $n\geq 1$,
\[
|s(\psi_k^{n-1})'(s)|\leq C \frac{2k+n}{2n}s^2.
\]
Moreover, a simple calculation yields
\[|t\operatorname{sinc}'(t)|=|\cos t-\operatorname{sinc}(t)|\leq C\min\{|t|^2,1\}.
\]

Therefore, for any $n\geq 1$,  the preceding bounds together with the fact that $\int^1_0\omega_n(u)du=1$, from \eqref{derivative-Rk-breaking}, show that
\begin{equation}
    \label{derivative-Rk-low-freq}
    |r\partial_rR_k(\lambda,b_r)|\leq C\frac{2k+n}{n}|\lambda|r^2,\quad \text{if }\  \frac{(2k+n)|\lambda|r^2}{n}\leq 1.
\end{equation}
Now, to obtain a uniform bound, we first let $n\geq4$.  By Lemma~\ref{lemma:laguerre} and \eqref{deriv:formula},
	\[
	|s(\psi_k^{n-1})'(s)|	\leq C\frac{2k+n}{n}s^2
	\min\left\{1,\left(\frac{(2k+n)s^2}{n}\right)^{-5/4}\right\}
	\leq C.
	\]
    Consequently, from \eqref{derivative-Rk-breaking}, for $n\geq 4$, it follows that
    \[|r\partial_rR_k(\lambda,b_r)|\leq C.\]
    On the other hand, for $1\leq n\leq 3$, we use expression  \eqref{direct-derivative-Mr} of the derivative of $M_r$
    \[r\partial_rM_rf=Q(A^{\mathcal K}_rf-M_rf)\]
    Since both $M_r$ and $A^{\mathcal K}_r$ are $L^2$-contractions, it follows from the Plancherel theorem that 
    \[|r\partial_rR_k(\lambda,b_r)|\leq 2Q=4n+4\leq 16 \quad (1\leq n\leq 3).\]
    Therefore, for all $n\geq 1$, these uniform bounds, together with \eqref{derivative-Rk-low-freq}, complete the proof of the desired estimate \eqref{derivative-Rk-final}. 
\end{proof}

We have proved the required high-frequency estimates for $R_k(\lambda,b_r)$ when $n\geq 3$, together with uniform radial derivative  estimates for $R_k(\lambda,b_r)$ valid for all $n\geq 1$. We conclude this section by showing that, in the remaining dimensions $n=1,2$, weaker high-frequency decay estimates can be obtained directly from the classical fixed-type Laguerre function bounds. In fact, as we shall see later, these estimates, combined with the radial-derivative bounds already established, will suffice for the subsequent variational arguments.

\begin{lemma}\label{low-dimensional-decay-Rk}
There exists an absolute constant $C>0$ such that for $n=1,2$, $k\geq0$,
$\lambda\neq0$, and $r>0$,
\begin{equation}\label{low-dimensional-decay}
	|R_k(\lambda,b_r)|
	\leq C\min\left\{1,\left(\frac{(2k+n)|\lambda|r^2}{n}\right)^{-1/6}\right\}.
		\end{equation}
	\end{lemma}
  \begin{proof}
Using Lemma~\ref{lemma:est-psi-usual}, applied with $\alpha=0$ and $\alpha=1$, respectively, we have
		\[
		|\psi_k^0(s)|\leq C\bigl((k+1)s^2\bigr)^{-1/6},
		\qquad
		|\psi_k^1(s)|\leq C\bigl((k+1)s^2\bigr)^{-2/3}.
		\]  
Now using $2/3\geq 1/6$, from the integral representation \eqref{eq:ball-spectral-multiplier} of $R_k(\lambda, b_r)$ it follows that 
\begin{align*}
    |R_k(\lambda,b_r)|\leq
			\int_0^1\omega_n(u)|\psi_k^{n-1}(ru\sqrt{|\lambda|})|\,du
			\leq C\bigl((k+1)|\lambda|r^2\bigr)^{-\frac16}	\int_0^1\omega_n(u)u^{-1/3}\,du,
\end{align*}
where the last integral is finite for both $n=1$ and $n=2$. Consequently,
		\[
		|R_k(\lambda,b_r)|\leq C\bigl((k+1)|\lambda|r^2\bigr)^{-\frac16}.
		\]
Combining this with $|R_k(\lambda,b_r)|\leq1$ proves \eqref{low-dimensional-decay}.
  \end{proof}
	\section{Proof of the main result}\label{Proof-of-the-main-result}
With the dimension-free Lipschitz estimates and spectral estimates established in the preceding sections, we now proceed to the proof of our main theorem. As outlined in the introduction, we treat the short and long variations separately, beginning with the short variations.
    
	\subsection{Short-variation}
Recall \begin{equation}\label{eq:shortdef}
 \mathcal V^{\mathrm{short}}_2(Mf)
 =\left(\sum_{m\in\Z}
 V_2(M_tf:2^m\le t\le2^{m+1})^2\right)^{1/2}.
\end{equation}
    
	\begin{theorem}\label{thm:main-short}
		For every $1<p<\infty$ there exists a constant $C_p>0$, independent of $n\ge1$, such that
		\begin{equation}\label{eq:main}
			\|\mathcal V^{\mathrm{short}}_2(Mf)\|_{L^p(\mathbb H^n)}
			\le C_p\|f\|_{L^p(\mathbb H^n)}.
		\end{equation}
		Consequently, for every $q\ge2$ the same bound holds for
		\[
		\left(\sum_{m\in\mathbb Z} V_q(M_tf:2^m\le t\le 2^{m+1})^q\right)^{1/q}.
		\]
	\end{theorem}  
To prove this theorem, we recall the following inequality for variation seminorms,
which reduces short variations to square functions	involving differences at dyadic subdivision points; see \cite[Lemma~2.1]{Bourgain-GAFA}.
\begin{lemma}\label{lemma:dyadic-subdivision}
		Let $m\in\mathbb Z$ and
		$\mathfrak a:[2^m,2^{m+1}]\to\mathbb C$ be continuous.
		Then
		\begin{align*}
			V_2(\mathfrak a(t):2^m\leq t\leq2^{m+1})
			\leq C\sum_{\ell=0}^{\infty}\left(\sum_{a=0}^{2^\ell-1}\left|
			\mathfrak{a}(2^m+2^{m-\ell}(a+1))
			-\mathfrak{a}(2^m+2^{m-\ell}a)\right|^2	\right)^{1/2},
		\end{align*}
		where $C>0$ is an absolute constant.
	\end{lemma}
In view of this lemma, it suffices to establish suitable square-function estimates for the differences of averages appearing on the right-hand side. We begin with the following dimension-free $L^p$ estimates. 
    	\begin{prop}\label{decay:ell}
		Let $2<p<\infty$. For every $\ell\ge0$,
		$j\in\mathbb Z$, and $0\le a<2^\ell$, one has
		\begin{equation}\label{eq:elldecay}
			\left\|\left(\sum_{m\in\mathbb Z}
			|(M_{2^m+2^{m-\ell}(a+1)}-M_{2^m+2^{m-\ell}a})S_{j+m}f|^2\right)^{1/2}\right\|_p
			\le C_p2^{-\ell p'/2}\|f\|_p.
		\end{equation}
        	Moreover,
		\begin{equation}\label{eq:elldecay:pbig2}
			\left\|\left(\sum_{m\in\mathbb Z}\sum_{a=0}^{2^\ell-1}
			|(M_{2^m+2^{m-\ell}(a+1)}-M_{2^m+2^{m-\ell}a})S_{j+m}f|^2\right)^{1/2}\right\|_p
			\le C_p2^{-\ell(p'-1)/2}\|f\|_p.
		\end{equation}
		The constants are independent of $n,\ell,j$, and $a$.
        \end{prop}
        \begin{proof}
Fix $\ell$ and $a$, and let $1<q<2$. We first show that
	\begin{equation}\label{eq:elldecay:1}
			\left\|\left(\sum_{m\in \mathbb Z}|(M_{2^m+2^{m-\ell}(a+1)}-M_{2^m+2^{m-\ell}a})g_m|^2\right)^{1/2}\right\|_q
			\le C_q2^{-\ell q/2}
			\left\|\left(\sum_{m\in\mathbb Z}|g_m|^2\right)^{1/2}\right\|_q.
		\end{equation}
        First note that the dimension-free Lipschitz estimate from
		Theorem~\ref{main:lip:thm} gives
		\begin{equation}\label{use:lip}
			\|(M_{2^m+2^{m-\ell}(a+1)}-M_{2^m+2^{m-\ell}a})g_m\|_q
			\le C_q\frac{2^{-\ell}}{1+a2^{-\ell}}\|g_m\|_q
			\le C_q2^{-\ell}\|g_m\|_q.
		\end{equation}
        Consequently, summing the $q$ th powers in $m$ yields the estimate
		\begin{equation}\label{eq:q}
			\left\|\left(\sum_m|(M_{2^m+2^{m-\ell}(a+1)}-M_{2^m+2^{m-\ell}a})g_m|^q\right)^{1/q}\right\|_q
			\le C_q2^{-\ell}
			\left\|\left(\sum_m|g_m|^q\right)^{1/q}\right\|_q.
		\end{equation}
        For the other end point, for any $m$, we observe that 
        \begin{align*}
            |(M_{2^m+2^{m-\ell}(a+1)}-M_{2^m+2^{m-\ell}a})g_m|
		&\le M_{2^m+2^{m-\ell}(a+1)}|g_m|+M_{2^m+2^{m-\ell}a}|g_m|\\
		&\le 2\,\mathcal M\left(\sup_{J\in \mathbb Z}|g_J|\right).
        \end{align*}
        The dimension-free Hardy--Littlewood maximal inequality
		(see Zienkiewicz \cite{Z}) therefore gives
		\begin{equation}\label{linfty}
			\left\|\sup_m|(M_{2^m+2^{m-\ell}(a+1)}-M_{2^m+2^{m-\ell}a})g_m|\right\|_q
			\le C_q\left\|\sup_m|g_m|\right\|_q.
		\end{equation}
        Then interpolating \eqref{eq:q} and \eqref{linfty} (in the sequence variable,  with parameter $q/2$ since
		$1/2=(q/2)/q$), proves \eqref{eq:elldecay:1}.

        In particular, applying \eqref{eq:elldecay:1} with $g_m=S_{m+j}f$ and using the Littlewood--Paley inequality (See Lemma~\ref{lem:LP}), we derive
		\begin{equation}\label{eq:elldecay:LP}
			\left\|\left(\sum_m
			|(M_{2^m+2^{m-\ell}(a+1)}-M_{2^m+2^{m-\ell}a})S_{j+m}f|^2\right)^{1/2}\right\|_q
			\le C_q2^{-\ell q/2}\|f\|_q.
		\end{equation}
        To pass to $p>2$, applying duality to the map sending $(g_m)_m$ to $((M_{2^m+2^{m-\ell}(a+1)}-M_{2^m+2^{m-\ell}a})g_m)_m$, the
		$L^{p'}(\ell^2)$ estimate \eqref{eq:elldecay:1},
		with $q=p'$, yields
		\[
		\left\|\left(\sum_m|(M_{2^m+2^{m-\ell}(a+1)}-M_{2^m+2^{m-\ell}a})g_m|^2\right)^{1/2}\right\|_p
		\le C_p2^{-\ell p'/2}
		\left\|\left(\sum_m|g_m|^2\right)^{1/2}\right\|_p.
		\]
		Applying this estimate to $g_m=S_{j+m}f$ and then
		using the Littlewood--Paley inequality proves \eqref{eq:elldecay}.

        Finally, since $p>2$, Minkowski's inequality in $L^{p/2}$
		and \eqref{eq:elldecay} imply
		\begin{align*}
			&\left\|\left(\sum_{m\in\mathbb Z}\sum_{a=0}^{2^\ell-1}
			|(M_{2^m+2^{m-\ell}(a+1)}-M_{2^m+2^{m-\ell}a})S_{j+m}f|^2\right)^{1/2}\right\|_p^2\\
			&\qquad\le \sum_{a=0}^{2^\ell-1}
			\left\|\left(\sum_{m\in\mathbb Z}
			|(M_{2^m+2^{m-\ell}(a+1)}-M_{2^m+2^{m-\ell}a})S_{j+m}f|^2\right)^{1/2}\right\|_p^2\\
			&\qquad\le C_p 2^\ell 2^{-\ell p'}\|f\|_p^2,
		\end{align*}
        which then proves \eqref{eq:elldecay:pbig2}.
        \end{proof}
        	\begin{prop}\label{decay:ell:p2}
		Let $1<p\le2$ and $0<\alpha<p/2$; when $p=2$ one may
		also choose $\alpha=1$. Uniformly for $\ell\ge0$,
		$j\in\mathbb Z$ and $0\le a<2^\ell$, one has
		\begin{equation}\label{eq:elldecay:pless2-single}
			\left\|\left(\sum_{m\in \mathbb Z}|(M_{2^m+2^{m-\ell}(a+1)}-M_{2^m+2^{m-\ell}a})S_{j+m}f|^2\right)^{1/2}\right\|_p
			\le C_{p,\alpha}2^{-\alpha\ell}\|f\|_p.
		\end{equation}
		Furthermore,
		\begin{equation}\label{decay:ell:pless2}
			\left\|\left(\sum_{m\in \mathbb Z}\sum_{a=0}^{2^\ell-1}
			|(M_{2^m+2^{m-\ell}(a+1)}-M_{2^m+2^{m-\ell}a})S_{j+m}f|^2\right)^{1/2}\right\|_p
			\le C_{p,\alpha}2^{-(\alpha-1/2)\ell}\|f\|_p.
		\end{equation}
		Here the constant $C_{p,\alpha}$ depends only on $p$ and $\alpha.$
	\end{prop}
    \begin{proof}
        Let $(g_m)_{m\in\mathbb Z}$ be a sequence of functions. By Theorem~\ref{main:lip:thm} we have 
        	\begin{align}
            \label{use:lip:p2}
        	    \|(M_{2^m+2^{m-\ell}(a+1)}-M_{2^m+2^{m-\ell}a})g_m\|_p&\leq C_{p} \frac{2^{m-\ell}}{2^m+2^{m-\ell}a} \|g_m\|_p\leq  C_p2^{-\ell}\|g_m\|_p,
        	\end{align}
		uniformly in $m$, $a$, and $\ell$.

        Let us first consider the case $1<p<2$. For each fixed $a$, the above estimate \eqref{use:lip:p2} immediately implies that
        	\begin{equation}\label{eq:q2}
				\left\|	\left(\sum_{m\in\mathbb Z}\left|
				(M_{2^m+2^{m-\ell}(a+1)}
				-M_{2^m+2^{m-\ell}a})g_m	\right|^p\right)^{1/p}\right\|_p
				\leq C_p2^{-\ell}\left\|\left(\sum_{m\in\mathbb Z}|g_m|^p\right)^{1/p}\right\|_p.
		\end{equation}
        Further note that
        	\[
		\left|
		(M_{2^m+2^{m-\ell}(a+1)}
		-M_{2^m+2^{m-\ell}a})g_m\right|
		\leq 2\sup_{r>0}M_r(|g_m|)= 2\mathcal M(|g_m|).
		\]
		Consequently, the dimension-free vector-valued
		maximal inequality  \eqref{vv:gg} (see Theorem~\ref{thm:vv:gg}) yields, for
		every $1<s<\infty$,
		\begin{equation}\label{linfty:p2}
	\left\|\left(\sum_{m\in\mathbb Z}\left|(M_{2^m+2^{m-\ell}(a+1)}-M_{2^m+2^{m-\ell}a})g_m\right|^s\right)^{1/s}\right\|_p
	\leq C_{p,s}\left\|\left(\sum_{m\in\mathbb Z}|g_m|^s\right)^{1/s}\right\|_p.
		\end{equation}
Fix $0<\alpha<p/2$ and choose $s>2$
		such that
        \begin{equation}
            \label{choice-s}
            \frac12=\frac{\alpha}{p}+\frac{1-\alpha}{s}.
        \end{equation}
Interpolating the two bounds from \eqref{eq:q2} and \eqref{linfty:p2}, we obtain
\begin{align*}
			\left\|\left(\sum_{m\in\mathbb Z}\left|(M_{2^m+2^{m-\ell}(a+1)}
			-M_{2^m+2^{m-\ell}a})g_m\right|^2\right)^{1/2}
			\right\|_p\leq C_{p,\alpha}2^{-\alpha\ell}
			\left\|\left(\sum_{m\in\mathbb Z}|g_m|^2\right)^{1/2}	\right\|_p.
		\end{align*} 
 	Taking $g_m=S_{j+m}f$ and applying the Littlewood--Paley inequality \eqref{eq:LP} (Lemma~\ref{lem:LP}) proves \eqref{eq:elldecay:pless2-single}.    

    We now establish \eqref{decay:ell:pless2}. First, using
		\eqref{use:lip:p2}, we obtain
		\begin{align*}
			\left\|	\left(\sum_{m\in \mathbb Z}\sum_{a=0}^{2^\ell-1}\left|
			(M_{2^m+2^{m-\ell}(a+1)}-M_{2^m+2^{m-\ell}a})g_m\right|^p\right)^{1/p}	\right\|_p
			&\leq
			C_p2^{-\ell}2^{\ell/p}\left\|\left(\sum_{m\in \mathbb Z}|g_m|^p\right)^{1/p}\right\|_p\\
			&=
			C_p2^{-(1-1/p)\ell}	\left\|\left(\sum_{m\in \mathbb Z}|g_m|^p\right)^{1/p}\right\|_p.
		\end{align*}
   On the other hand, using the dimension-free vector-valued maximal estimate \eqref{vv:gg} (see Theorem~\ref{thm:vv:gg}), for any $1<s<\infty$, we have
 \begin{align*}
			&\left\|\left(\sum_{{m\in \mathbb Z}}\sum_{a=0}^{2^\ell-1}
			\left|(M_{2^m+2^{m-\ell}(a+1)}-M_{2^m+2^{m-\ell}a})g_m\right|^s\right)^{1/s}\right\|_p\\
			&\qquad\leq2\left\|
			\left(\sum_{m\in \mathbb Z}\sum_{a=0}^{2^\ell-1}|\mathcal M(g_m)|^s\right)^{1/s}\right\|_p\\
			&\qquad=2^{1+\ell/s}\left\|\left(\sum_{m\in \mathbb Z}|\mathcal M(g_m)|^s\right)^{1/s}\right\|_p\leq C_{p,s}2^{\ell/s}\left\|\left(\sum_{m\in \mathbb Z}|g_m|^s\right)^{1/s}\right\|_p.
		\end{align*}  
Interpolating these two estimates, with $s>2$ chosen as above (see \eqref{choice-s}), gives
		\begin{align*}
				&\left\|\left(\sum_{m\in \mathbb Z}\sum_{a=0}^{2^\ell-1}
				\left|(M_{2^m+2^{m-\ell}(a+1)}-M_{2^m+2^{m-\ell}a})g_m\right|^2\right)^{1/2}\right\|_p\\
				&\qquad\leq
				C_{p,\alpha}2^{-\alpha(1-1/p)\ell}2^{(1-\alpha)\ell/s}\left\|
				\left(\sum_{m\in \mathbb Z}|g_m|^2\right)^{1/2}	\right\|_p.\\
				&\qquad=
				C_{p,\alpha}2^{-(\alpha-1/2)\ell}\left\|
				\left(\sum_{m\in \mathbb Z}|g_m|^2\right)^{1/2}\right\|_p.
		\end{align*}    
        where in the last step we have used the relation \eqref{choice-s}. Therefore, taking $g_m=S_{j+m}f$ and using \eqref{eq:LP} completes the proof of
		\eqref{decay:ell:pless2}.

        Lastly, consider the case $p=2$. From
		\eqref{use:lip:p2} we immediately see that 
		\[	\left\|\left(\sum_{m\in\mathbb Z}
		\left|	(M_{2^m+2^{m-\ell}(a+1)}-M_{2^m+2^{m-\ell}a})g_m\right|^2\right)^{1/2}
		\right\|_2\leq C2^{-\ell}\left\|\left(\sum_{m\in\mathbb Z}|g_m|^2\right)^{1/2}\right\|_2.
		\]
        Then summing the last expression  over
		$0\leq a<2^\ell$ yields
		\begin{align*}
			\left\|\left(	\sum_{m\in \mathbb Z}\sum_{a=0}^{2^\ell-1}
			\left|	(M_{2^m+2^{m-\ell}(a+1)}-M_{2^m+2^{m-\ell}a})g_m\right|^2\right)^{1/2}\right\|_2
			\leq
			C2^{-\ell/2}
			\left\|	\left(\sum_{m\in \mathbb Z}|g_m|^2\right)^{1/2}\right\|_2.
		\end{align*}
		Therefore, as in the previous case, the Littlewood--Paley inequality now gives both assertions  \eqref{eq:elldecay:pless2-single} and \eqref{decay:ell:pless2} with $\alpha=1$. Now since $\ell>0$, these then immediately imply the corresponding estimates for $0<\alpha<1$, completing the proof.
    \end{proof}
    	\begin{prop}
		There exists $C>0$,
		independent of $n\ge3$, $\ell\ge0$ and $j\in\mathbb Z$,
		such that
		\begin{equation}\label{eq:elldecay:l2}
			\left\|\left(\sum_{m\in\mathbb Z}\sum_{a=0}^{2^\ell-1}
			|(M_{2^m+2^{m-\ell}(a+1)}-M_{2^m+2^{m-\ell}a})S_{j+m}f|^2\right)^{1/2}\right\|_2
			\le C_\varepsilon	2^{-(1-\varepsilon)\ell/2}2^{-\varepsilon|j|}\|f\|_2
		\end{equation}
		holds for all $\varepsilon\in (0,1).$
	\end{prop}
    \begin{proof}
        For the sake of convenience, in what follows, we denote $\nu^2=(2k+n)|\lambda|/n$. We then record that, for $n\geq 3$, the high-frequency estimate \eqref{eq:R-high-frequency}
		and the radial-derivative estimate \eqref{derivative-Rk-final} established in the previous section yield,
		\begin{equation}\label{eq:short-spectral-inputs}
			|R_k(\lambda,b_r)|\le C\min\{1,(\nu r)^{-2}\},\qquad	|r\partial_rR_k(\lambda,b_r)|	\le C\min\{(\nu r)^2,1\}.
		\end{equation}
		where the constants in these bounds are independent of
		$n,k,\lambda$, and $r$.

        Fix $m\in\mathbb Z$, $\ell\ge0$, and $0\le a<2^\ell$. Now since 
		\[
		2^m\le 2^m+2^{m-\ell}a	<2^m+2^{m-\ell}(a+1)\le 2^{m+1},
		\]
		the fundamental theorem of calculus and \eqref{eq:short-spectral-inputs} give
		\begin{align*}
			\big|R_k(\lambda,b_{2^m+2^{m-\ell}(a+1)})
			-R_k(\lambda,b_{2^m+2^{m-\ell}a})\big|
			&\le C\int_{2^m+2^{m-\ell}a}^{2^m+2^{m-\ell}(a+1)}\min\{(\nu t)^2,1\}\,\frac{dt}{t}\\
			&\le C\log\left(\tfrac{2^m+2^{m-\ell}(a+1)}
			{2^m+2^{m-\ell}a}\right)\min\{(2^m\nu)^2,1\},
		\end{align*}
		which, in view of the observation that 
		\[
		\log\left(\tfrac{2^m+2^{m-\ell}(a+1)}{2^m+2^{m-\ell}a}\right)\le 2^{-\ell},
		\]
		implies
		\begin{equation}\label{part1}
			\big|R_k(\lambda,b_{2^m+2^{m-\ell}(a+1)})-R_k(\lambda,b_{2^m+2^{m-\ell}a})\big|
			\le C2^{-\ell}\min\{(2^m\nu)^2,1\}.
		\end{equation}
 		On the other hand, the high-frequency estimate in
		\eqref{eq:short-spectral-inputs} yields
		\begin{equation}\label{part2}
\big|R_k(\lambda,b_{2^m+2^{m-\ell}(a+1)})-R_k(\lambda,b_{2^m+2^{m-\ell}a})\big|
			\le C\min\{1,(2^m\nu)^{-2}\}.
		\end{equation}  
	 For any $\varepsilon\in (0,1)$, combining \eqref{part1} and \eqref{part2} with weights $1-\varepsilon/2$ and $\varepsilon/2$, respectively, we further derive that
		\begin{align}
			&\big|R_k(\lambda,b_{2^m+2^{m-\ell}(a+1)})
			-R_k(\lambda,b_{2^m+2^{m-\ell}a})\big|\\&\qquad\leq C \left(2^{-\ell}\min\{1,(2^m\nu)^{2}\}\right)^{1-\frac{\varepsilon}2}\left(\min\{1,(2^m\nu)^{-2}\}\right)^{\frac{\varepsilon}{2}}\notag\\
			&\qquad\le C2^{-\ell(1-\varepsilon/2)}
			\min\{(2^m\nu)^{2-\varepsilon},(2^m\nu)^{-\varepsilon}\}\notag\\
			&\qquad\le C2^{-\ell(1-\varepsilon/2)}
			\min\{(2^m\nu)^{\varepsilon},(2^m\nu)^{-\varepsilon}\}.
			\label{eq:short-spectral-interpolation}
		\end{align}   
      We next claim that, for every $0<\varepsilon<1$,
		\begin{equation}\label{eq:short-weighted-poisson}
\sum_{m\in\mathbb Z}\min\{(2^m\nu)^{2\varepsilon},(2^m\nu)^{-2\varepsilon}\}\big|e^{-2^{j+m}\nu}-e^{-2^{j+m+1}\nu}\big|^2
\le C_{\varepsilon} 2^{-2\varepsilon|j|}.
		\end{equation}
		Indeed, for $x>0$,
		\[
		\min\{x^\varepsilon,x^{-\varepsilon}\} \le 2^{-\varepsilon|j|}\max\{(2^jx)^\varepsilon,(2^jx)^{-\varepsilon}\}.
		\]
		On the other hand,
		\[|e^{-t}-e^{-2t}|\le C\min\{t,e^{-t}\}\qquad t>0.\]
		Consequently, the left hand side of \eqref{eq:short-weighted-poisson} is dominated by 
		\[
	2^{-2\varepsilon|j|}\sum_{m\in\mathbb Z}	\max\{(2^{j+m}\nu)^{2\varepsilon},
		(2^{j+m}\nu)^{-2\varepsilon}\}\big|e^{-2^{j+m}\nu}-e^{-2^{j+m+1}\nu}\big|^2.
		\]
For each fixed $\varepsilon\in(0,1)$, the sum in the above expression is uniformly bounded in $j$ and $\nu$, with a constant depending only on $\varepsilon$, proving \eqref{eq:short-weighted-poisson}. 
It now follows from \eqref{eq:short-spectral-interpolation}
		and \eqref{eq:short-weighted-poisson} that
		\begin{align*}
			&\sum_{m\in \mathbb Z}\sum_{a=0}^{2^\ell-1}
			|R_k(\lambda,b_{2^m+2^{m-\ell}(a+1)})
			-R_k(\lambda,b_{2^m+2^{m-\ell}a})|^2
			|e^{-2^{j+m}\nu}-e^{-2^{j+m+1}\nu}|^2\\
			&\qquad\le C_{\varepsilon}
			2^\ell 2^{-2\ell(1-\varepsilon/2)}
			2^{-2\varepsilon|j|}
			=C_{\varepsilon} 2^{-(1-\varepsilon)\ell}
			2^{-2\varepsilon|j|}.
		\end{align*}
 By the Plancherel theorem, we finally derive
 \begin{align*}
		&\left\|\left(\sum_m\sum_{a=0}^{2^\ell-1}
			|(M_{2^m+2^{m-\ell}(a+1)}-M_{2^m+2^{m-\ell}a})S_{j+m}f|^2\right)^{1/2}\right\|_2\\
			&\qquad\le C_{\varepsilon}2^{-(1-\varepsilon)\ell/2}
			2^{-\varepsilon|j|}\|f\|_2,
		\end{align*}
        completing the proof.
    \end{proof}
 We next establish the corresponding $L^2$ estimate for $n=1,2$. 
\begin{prop}
 \label{low-dimensional-short-prop}
There exists an absolute constant $C>0$ such that for $n=1,2$, $\ell\geq0$,
		$j\in\mathbb Z$, and $f\in L^2(\He)$,
		\begin{equation}\label{low-dimensional-short-prop-est}
				\left\|\left(\sum_{m\in\mathbb Z}	\sum_{a=0}^{2^\ell-1}
				\left|\left(M_{2^m+2^{m-\ell}(a+1)}-M_{2^m+2^{m-\ell}a}\right)S_{j+m}f\right|^2\right)^{1/2}
				\right\|_2\leq
				C2^{-\ell/4}2^{-|j|/12}\|f\|_2
		\end{equation}   
\end{prop}
\begin{proof}
As before, we write $\nu^2=(2k+n)|\lambda|/n.$ Notice that  by Lemma~\ref{derivative-Rk-lemma}, for every  $n\geq1$, we have 
		\begin{equation}\label{low-dim-derivative}
			|r\partial_rR_k(\lambda,b_r)|	\leq C\min\{(r\nu)^2,1\}.
		\end{equation}    
	Now fix $m\in\mathbb Z$, $\ell\geq0$, and $0\leq a<2^\ell$. Using the fundamental theorem of calculus along with \eqref{low-dim-derivative}, we see that
    \begin{align}\label{low-dim-difference-1}
        	\big|R_k(\lambda,b_{2^m+2^{m-\ell}(a+1)})-R_k(\lambda,b_{2^m+2^{m-\ell}a})\big|
				\leq C2^{-\ell}\min\{(2^m\nu)^2,1\}.
    \end{align}
On the other hand, Lemma~\ref{low-dimensional-decay-Rk} yields
\begin{equation}\label{low-dim-difference-2}
\big|R_k(\lambda,b_{2^m+2^{m-\ell}(a+1)})-R_k(\lambda,b_{2^m+2^{m-\ell}a})\big|
		\leq C\min\{1,(2^m\nu)^{-1/3}\}.
\end{equation}
	Combining \eqref{low-dim-difference-1} and \eqref{low-dim-difference-2} with weights $3/4$ and $1/4$, respectively, we derive that
    \begin{align}\label{low-dim-interpolated}
\big|R_k(\lambda,b_{2^m+2^{m-\ell}(a+1)})-	R_k(\lambda,b_{2^m+2^{m-
\ell}a})\big|
		\leq C2^{-3\ell/4} \min\{(2^m\nu)^{3/2},(2^m\nu)^{-1/12}\}.
    \end{align}
 We next claim that 
\begin{equation}\label{low-dim-dyadic-sum}
    \sum_{m\in\mathbb Z}\min\{(2^m\nu)^3,(2^m\nu)^{-1/6}\}\big|e^{-2^{j+m}\nu}-e^{-2^{j+m+1}\nu}\big|^2
				\leq C2^{-|j|/6}.
\end{equation}
	Indeed, using $|e^{-t}-e^{-2t}|\le C\min\{t,e^{-t}\}$, when $j\geq0$, the left-hand side is dominated by
		\[
		C2^{-3j}\sum_{m\in\mathbb Z}(2^{j+m}\nu)^3\big|e^{-2^{j+m}\nu}-e^{-2^{j+m+1}\nu}\big|^2
		\leq C2^{-3j}.
		\]
	Likewise, when $j<0$, it is bounded by
		\[
		C2^{j/6}\sum_{m\in\mathbb Z}(2^{j+m}\nu)^{-1/6} \big|e^{-2^{j+m}\nu}-e^{-2^{j+m+1}\nu}\big|^2
		\leq C2^{j/6}.
		\]
     Now, using \eqref{low-dim-interpolated} and \eqref{low-dim-dyadic-sum}, we obtain  
     \begin{align*}
         	\sum_{m\in\mathbb Z}\sum_{a=0}^{2^\ell-1}\big|
			R_k(\lambda,b_{2^m+2^{m-\ell}(a+1)})-R_k(\lambda,b_{2^m+2^{m-\ell}a})\big|^2\big|e^{-2^{j+m}\nu}-e^{-2^{j+m+1}\nu}\big|^2
			\leq C2^{-\ell/2}2^{-|j|/6}.
     \end{align*}
     Therefore, using the Plancherel theorem, the desired estimate \eqref{low-dimensional-short-prop-est} follows.
\end{proof}
    \begin{proof}[Proof of Theorem~\ref{thm:main-short}]
    Let $f\in \mathcal S(\mathbb{H}^n)$. First note that, the standard dyadic decomposition of $2$-variation, followed by the Littlewood--Paley decomposition $f=\sum_jS_{j+m}f$  gives
		\begin{align}
			\|\mathcal V^{\mathrm{short}}_2(Mf)\|_p
			&\le C\sum_{\ell=0}^\infty\sum_{j\in\mathbb Z}
			\left\|\left(\sum_{m\in\mathbb Z}\sum_{a=0}^{2^\ell-1}
			|(M_{2^m+2^{m-\ell}(a+1)}-M_{2^m+2^{m-\ell}a})S_{j+m}f|^2\right)^{1/2}\right\|_p.
			\label{eq:short-dyadic-reduction}
		\end{align}
	We now show that the right-hand side is
		bounded by $C_p\|f\|_p$.

Combining \eqref{eq:elldecay:l2}, with	$\varepsilon=1/2$, and \eqref{low-dimensional-short-prop-est}, we obtain, uniformly for all $n\geq1$,
	\begin{equation}\label{eq:short-L2-fixed-epsilon}
		\left\|\left(	\sum_{m\in\mathbb Z}\sum_{a=0}^{2^\ell-1}
		\left|(M_{2^m+2^{m-\ell}(a+1)}-M_{2^m+2^{m-\ell}a})S_{j+m}f\right|^2
		\right)^{1/2}\right\|_2
		\leq C2^{-\ell/4}2^{-|j|/12}\|f\|_2.
	\end{equation}
		Then, after summation over $\ell$ and $j$, this proves the case $p=2$ .

        Next, we let $1<p<2$. Choose $s$ and $\alpha$ such that $1<s<p$ and $1/2<\alpha<s/2$. Then using
		\eqref{decay:ell:pless2}, we see that
		\begin{equation}\label{eq:short-auxiliary-below-two}
			\left\|\left(\sum_{m\in\mathbb Z}\sum_{a=0}^{2^\ell-1}
			|(M_{2^m+2^{m-\ell}(a+1)}-M_{2^m+2^{m-\ell}a})S_{j+m}f|^2\right)^{1/2}\right\|_s
			\le C_{s,\alpha}2^{-(\alpha-1/2)\ell}\|f\|_s.
		\end{equation}
        Now choose $0<\theta<1$ so that
		\[
		\frac1p=\frac{1-\theta}{s}+\frac\theta2.
		\]
		Then, interpolating \eqref{eq:short-auxiliary-below-two}
		with \eqref{eq:short-L2-fixed-epsilon}, therefore gives
		\begin{equation}\label{eq:short-interpolation-below-two}
			\left\|\left(\sum_{m\in\mathbb Z}\sum_{a=0}^{2^\ell-1}
			|(M_{2^m+2^{m-\ell}(a+1)}-M_{2^m+2^{m-\ell}a})S_{j+m}f|^2\right)^{1/2}\right\|_p
			\le C_p
			2^{-[(1-\theta)(\alpha-1/2)+\theta/4]\ell}
			{2^{-\theta|j|/12}}\|f\|_p.
		\end{equation}
        	After fixing $s$ and $\alpha$ in terms of $p$, both decay exponents depend only on $p$ and are strictly positive, so the right-hand side
		of \eqref{eq:short-dyadic-reduction} is summable.

        Finally, let $2<p<\infty$. Fix $s>p$, and set
		$s'=s/(s-1)$. From Proposition~\ref{decay:ell} now it follows that
		\begin{equation}\label{eq:short-auxiliary-above-two}
			\left\|\left(\sum_m\sum_{a=0}^{2^\ell-1}
			|(M_{2^m+2^{m-\ell}(a+1)}-M_{2^m+2^{m-\ell}a})S_{j+m}f|^2\right)^{1/2}\right\|_s
			\le C_s2^{-(s'-1)\ell/2}\|f\|_s.
		\end{equation}
        Then, with $0<\theta<1$ chosen so that
		\[\frac1p=\frac{1-\theta}{s}+\frac\theta2,\] interpolation with
		\eqref{eq:short-L2-fixed-epsilon} yields
        \begin{align}
            \label{eq:short-interpolation-above-two}
			&\left\|\left(\sum_m\sum_{a=0}^{2^\ell-1}
			|(M_{2^m+2^{m-\ell}(a+1)}-M_{2^m+2^{m-\ell}a})S_{j+m}f|^2\right)^{1/2}\right\|_p\notag\\
			&\qquad\qquad \le C_p
			2^{-[(1-\theta)(s'-1)/2+\theta/4]\ell}
			\blue{2^{-\theta|j|/12}}\|f\|_p.
        \end{align}
        Again the decay in $\ell$ and $|j|$ is strictly
		positive and hence the right-hand side is summable.
        
        Therefore, summing over $\ell$ and $j$ in \eqref{eq:short-dyadic-reduction}, and using \eqref{eq:short-interpolation-below-two} and \eqref{eq:short-interpolation-above-two} we complete the proof of \eqref{eq:main} for Schwartz functions. The general case then follows as usual by density. 

        Finally, the assertion
		for $q\ge2$ follows from the monotonicity of
		$\ell^\rho$ norms and of $q$-variation.
    \end{proof}
	\subsection{Long-variation}
This section is dedicated to proving dimension--free estimates for \textit{long variations}. To start with, we prove the following $L^2$ estimate for $n\geq3$. 

\begin{prop}
\label{prop:long:l2}
		There exists $C>0$,
		independent of $n\ge3$, and $j\in\mathbb Z$,
		such that
		\begin{equation}\label{long:l2}
			\left\|\left(\sum_{m\in\mathbb Z}
			|(M_{2^m}S_{j+m}-\mathbb{P}_{2^m}S_{j+m})f|^2\right)^{1/2}\right\|_2
			\leq C 2^{-|j|}\|f\|_2
		\end{equation}
		holds uniformly.
	\end{prop}
\begin{proof}
As usual, we denote $\nu^2=(2k+n)|\lambda|/n$, and recall the estimates \eqref{eq:R-high-frequency}
		and \eqref{derivative-Rk-final} stating
		\begin{equation}\label{eq:short-spectral-inputs:1}
			|R_k(\lambda,b_r)|\le C\min\{1,(\nu r)^{-2}\},\qquad	|r\partial_rR_k(\lambda,b_r)|	\le C\min\{(\nu r)^2,1\}.
		\end{equation}
		where the constants in these bounds are independent of
		$n,k,\lambda$, and $r$. When $r\nu\leq 1$, using \eqref{eq:R-low-frequency} we derive
\begin{align}
\label{long:1}
|R_k(\lambda,b_r)-e^{-r\nu}|
\leq |R_k(\lambda,b_r)-1|+|1-e^{-r\nu}|
\leq C(r\nu)^2+r\nu\leq Cr\nu,
\end{align}
here the constant $C$ is independent of
		$n,k,\lambda$, and $r$. When $r\nu\geq 1,$ using \eqref{eq:short-spectral-inputs:1}, we can also derive    
\begin{align}
\label{long:2}
|R_k(\lambda,b_r)-e^{-r\nu}|
\leq C(\nu r)^{-2},
\end{align}
and thus we conclude the following essential estimate
\begin{align}
\label{long:use}
 |R_k(\lambda,b_r)-e^{-r\nu}|\leq C \min\{r\nu,  (\nu r)^{-2}\},   
\end{align}
where the constant $C$ is independent of
		$n,k,\lambda$, and $r$. We next claim that
		\begin{equation}\label{eq:long:spec}
\sum_{m\in\mathbb Z}(\min\{(2^m\nu),(2^m\nu)^{-2}\})^2\big|e^{-2^{j+m}\nu}-e^{-2^{j+m+1}\nu}\big|^2
\leq C 2^{-2|j|},
		\end{equation}
with a uniform constant $C>0,$ and using Plancherel \eqref{eq:long:spec} will imply \eqref{long:l2}. We give the proof for $j\geq 0.$ Using \eqref{long:use} we get
\begin{align}
|R_k(\lambda,b_{2^m})-e^{-2^m\nu}|\leq C\,2^m\nu
=C\,2^{-j}(2^{j+m}\nu), 
\end{align}
and consequently we obtain
\begin{align}
&\sum_m
|R_k(\lambda,b_{2^m})-e^{-2^m\nu}|^2
\big|e^{-2^{j+m}\nu}-e^{-2^{j+m+1}\nu}\big|^2\\
&\leq C\,2^{-2j}
\sum_m(2^{j+m}\nu)^2
\big|e^{-2^{j+m}\nu}-e^{-2^{j+m+1}\nu}\big|^2
\leq C\,2^{-2j},
\end{align}
with a uniform constant $C>0.$ Similarly, one can prove \eqref{eq:long:spec} for $j<0,$ and this concludes the proof of Proposition~\ref{prop:long:l2}.
\end{proof}
We next establish the corresponding estimate in the low-dimensional cases $n=1,2$. Although the high-frequency decay is weaker in these dimensions, Lemma~\ref{low-dimensional-decay-Rk}, together with the radial-derivative estimate of Lemma~\ref{derivative-Rk-lemma}, provides sufficient decay for the long-variation argument.
\begin{prop}\label{low-dimensional-long-prop}
		There exists an absolute constant $C>0$ such that for $n=1,2$, $j\in\mathbb Z$,
		and $f\in L^2(\mathbb H^n)$,
		\begin{equation}\label{low-dimensional-long-est}
			\left\|\left(\sum_{m\in\mathbb Z}|(M_{2^m}-\mathbb P_{2^m})S_{j+m}f|^2\right)^{1/2}\right\|_2
			\leq C2^{-|j|/3}\|f\|_2.
		\end{equation}
	\end{prop}
    \begin{proof}
    As before, when $r\nu\leq 1$, using \eqref{eq:R-low-frequency} we derive
\begin{align}
\label{low-long:1}
|R_k(\lambda,b_r)-e^{-r\nu}|
\leq |R_k(\lambda,b_r)-1|+|1-e^{-r\nu}|
\leq C(r\nu)^2+r\nu\leq Cr\nu,
\end{align}
here the constant $C$ is independent of $k,\lambda$, and $r$. 
On the other hand, when $r\nu\geq 1,$ using Lemma~\ref{low-dimensional-decay-Rk}, we derive    
\begin{align}
\label{low-long:2}
|R_k(\lambda,b_r)-e^{-r\nu}|
\leq C(r\nu)^{-1/3}.
\end{align}
Thus,
\begin{align}
\label{low-long:use}
 |R_k(\lambda,b_r)-e^{-r\nu}|\leq C\min\{r\nu,(r\nu)^{-1/3}\}. 
\end{align}
Then, as in the proof of the previous proposition, we can show that 
\begin{equation}
    \sum_{m\in\mathbb Z}\min\{(2^m\nu)^2,(2^m\nu)^{-2/3}\}\big|e^{-2^{j+m}\nu}-e^{-2^{j+m+1}\nu}\big|^2
				\leq C2^{-2|j|/3}.
\end{equation}
In fact, for $j\geq0$, up to a constant multiple, the left-hand side is bounded by $2^{-2j}$, while for $j<0$ it is bounded by $2^{2j/3}$. Then, proceeding as in the proof of Proposition~\ref{prop:long:l2}, we get \eqref{low-dimensional-long-est}.		
    \end{proof}
    
We now state the main dimension--free estimate for long variation. 

\begin{theorem}\label{thm:dim-free-long}
Let $1<p<\infty$ and $2<q<\infty.$ Then there exists a constant $C_{p, q}>0,$ independent of $n\geq 1$, such that 
\begin{align}
\label{main:result}
\|V_{q}(M_{2^m} f: m\in \Z )\|_{L^p(\Ha)}\leq C_{p, q}\,\|f\|_{L^p(\Ha)}.    
\end{align}    
\end{theorem}

\begin{proof}
Writing $f=\sum_{j} S_{j+m}f,$ and triangle inequality we have 
\begin{align}
&\|V_q(M_{2^m}f:m\in\mathbb Z)\|_{L^p(\Ha)}
\leq
\|V_q(\mathbb{P}_{2^m}f:m\in\mathbb Z)\|_{L^p(\Ha)}
+\big\|\big(\sum_m|(M_{2^m}-\mathbb{P}_{2^m})f|^2\big)^{1/2}\big\|_{L^p(\Ha)}\nonumber\\
&\qquad\leq \|V_q(\mathbb{P}_{2^m}f:m\in\mathbb Z)\|_{L^p(\Ha)}
+\sum_{j\in \Z}\big\|\big(\sum_m|(M_{2^m}S_{j+m}-\mathbb{P}_{2^m}S_{j+m})f|^2\big)^{1/2}\big\|_{L^p(\Ha)}.\label{long:step2}
\end{align}
Following Theorem~\ref{thm:dim-free:Poisson}, the first term already satisfies the required dimension--free estimate. For the second term, using \eqref{vv:gg} we get 
\begin{align}
\label{vv:lac}
\big\|\big(\sum_{m\in \Z} |M_{2^{m}}S_{j+m}f|^{2}\big)^{1/2}\big\|_{L^p(\Ha)}\leq C_{p} \big\|\big(\sum_{m\in \Z} |S_{j+m}f|^{2}\big)^{1/2}\big\|_{L^p(\Ha)}\leq C_{p} \|f\|_{L^p(\Ha)}
\end{align}
for $1<p<\infty.$ Similarly, 
\begin{align}
\label{vv:poisson}
\big\|\big(\sum_{m\in \Z} |\mathbb{P}_{2^{m}}S_{j+m}f|^{2}\big)^{1/2}\big\|_{L^p(\Ha)}\leq C_{p} \big\|\big(\sum_{m\in \Z} |S_{j+m}f|^{2}\big)^{1/2}\big\|_{L^p(\Ha)}\leq C_{p} \|f\|_{L^p(\Ha)},
\end{align}
for $1<p<\infty.$
Now combining Propositions~\ref{prop:long:l2} and \ref{low-dimensional-long-prop},
	we have, for every $n\geq1$,
\begin{align}
\label{vv:l2}
\left\|\left(\sum_{m\in\mathbb Z}
			|(M_{2^m}S_{j+m}-\mathbb{P}_{2^m}S_{j+m})f|^2\right)^{1/2}\right\|_{L^2(\Ha)}
			\leq C 2^{-|j|/3}\|f\|_{L^2(\Ha)}.    
\end{align}
 Triangle inequality with \eqref{vv:lac}, \eqref{vv:poisson} and subsequently interpolating with \eqref{vv:l2}, for $1<p<\infty$ there exists $\delta_{p}>0$ such that
\begin{align}
\label{vv:lp}
\left\|\left(\sum_{m\in\mathbb Z}
			|(M_{2^m}S_{j+m}-\mathbb{P}_{2^m}S_{j+m})f|^2\right)^{1/2}\right\|_{L^p(\Ha)}
			\leq C_p 2^{-\delta_{p}|j|}\|f\|_{L^p(\Ha)}.    
\end{align}
where $C_p$ and $\delta_p>0$ are independent of $n$.
Now the dimension--free estimate for long variation follows from \eqref{long:step2}, and summing \eqref{vv:lp} in $j\in \Z.$

\end{proof}

	\subsection{Completion of the proof of the main theorem}
    \begin{proof}[Proof of Theorem~\ref{Main-thm-dimfree}]
Let $1<p<\infty$, $q>2$, and $n\geq1$. Recalling
\begin{align}
 \mathcal V^{\mathrm{short}}_{q}(Mf(x))=\left(\sum_{m\in\Z}
 V_q(M_tf(x):2^m\le t\le2^{m+1})^q\right)^{1/q},    
\end{align} 
by the standard decomposition into long and short variations, we have	
\begin{align*}
V_q(M_rf:r>0)&\leq C_q\left(\mathcal V_q^{\mathrm{long}}(Mf)+\mathcal V_q^{\mathrm{short}}(Mf)\right)\\
&\leq C_q\left(	\mathcal V_q^{\mathrm{long}}(Mf)+\mathcal V_2^{\mathrm{short}}(Mf)	\right),
\end{align*}        
where the last inequality follows from the monotonicity of variation seminorms and the inclusion $\ell^2\subseteq\ell^q$ for $q>2$.    
Consequently, applying the short- and long-variation estimates established in Theorems~\ref{thm:main-short}, and \ref{thm:dim-free-long}, respectively, we obtain
		\begin{align*}
			\|V_q(M_rf:r>0)\|_{L^p(\Ha)}
			&\leq C_q\left(	\|\mathcal V_q^{\mathrm{long}}(Mf)\|_{L^p(\Ha)}
			+\|\mathcal V_2^{\mathrm{short}}(Mf)\|_{L^p(\Ha)}\right)\\
			&\leq C_{p,q}\|f\|_{L^p(\Ha)},
		\end{align*}
where $C_{p,q}$ is independent of $n$. This completes the proof.
 \end{proof}
	\section*{Acknowledgment}	
PG (Faculty Registration No.: IFA24-MA-207) is supported by the INSPIRE Faculty Fellowship from the Department of Science and Technology, Government of India.
AG gratefully acknowledges the support by the Industrial Consultancy and Sponsored Research (IC \& SR), Indian Institute of Technology Madras for the New Faculty Initiation Grant RF25261459MANFIG009296.

\end{document}